\documentclass[11pt]{amsart}

\usepackage[margin=1.1in]{geometry}
\usepackage{amsmath,amssymb,amsthm,mathtools}
\usepackage{enumitem}
\usepackage[colorlinks=true,linkcolor=blue!50!black,citecolor=green!40!black,urlcolor=blue!50!black]{hyperref}
\usepackage[capitalize,nameinlink]{cleveref}
\usepackage{xcolor}

\newtheorem{theorem}{Theorem}[section]
\newtheorem{proposition}[theorem]{Proposition}
\newtheorem{lemma}[theorem]{Lemma}
\newtheorem{corollary}[theorem]{Corollary}
\newtheorem{maintheorem}{Theorem}

\theoremstyle{definition}
\newtheorem{definition}[theorem]{Definition}
\newtheorem{example}[theorem]{Example}
\newtheorem{conjecture}[theorem]{Conjecture}
\theoremstyle{remark}
\newtheorem{remark}[theorem]{Remark}
\crefname{maintheorem}{Theorem}{Theorems}
\numberwithin{equation}{section}

\AddToHook{env/lemma/begin}{\crefalias{theorem}{lemma}}
\AddToHook{env/proposition/begin}{\crefalias{theorem}{proposition}}
\AddToHook{env/corollary/begin}{\crefalias{theorem}{corollary}}
\AddToHook{env/definition/begin}{\crefalias{theorem}{definition}}
\AddToHook{env/example/begin}{\crefalias{theorem}{example}}
\AddToHook{env/remark/begin}{\crefalias{theorem}{remark}}

\newcommand{\D}{\mathbb{D}}
\newcommand{\T}{\mathbb{T}}
\newcommand{\C}{\mathbb{C}}
\newcommand{\N}{\mathbb{N}}
\newcommand{\Z}{\mathbb{Z}}
\newcommand{\cM}{\mathcal{M}}
\newcommand{\cN}{\mathcal{N}}
\newcommand{\cH}{\mathcal{H}}
\newcommand{\cL}{\mathcal{L}}
\newcommand{\cR}{\mathcal{R}}
\newcommand{\cB}{\mathcal{B}}
\newcommand{\cE}{\mathcal{E}}
\newcommand{\cF}{\mathcal{F}}
\newcommand{\cG}{\mathcal{G}}
\newcommand{\cC}{\mathcal{C}}
\newcommand{\cV}{\mathcal{V}}
\newcommand{\HS}{\mathcal{S}_2}
\newcommand{\TC}{\mathcal{S}_1}
\newcommand{\Hil}{H^2(\D^2)}
\newcommand{\ip}[2]{\langle #1, #2\rangle}
\newcommand{\clspan}{\overline{\operatorname{span}}}
\DeclareMathOperator{\spn}{span}
\DeclareMathOperator{\dist}{dist}
\DeclareMathOperator{\tr}{tr}
\DeclareMathOperator{\ind}{ind}
\DeclareMathOperator{\ran}{ran}
\DeclareMathOperator{\rank}{rank}
\DeclareMathOperator{\Gram}{Gram}
\DeclareMathOperator{\Tor}{Tor}
\DeclareMathOperator{\ord}{ord}
\DeclareMathOperator*{\slim}{SOT\text{-}lim}
\newcommand{\Mah}{\mathfrak{M}}   

\begin{document}

\title[Hilbert--Schmidt submodules of the Hardy space over the bidisk]{Hilbert--Schmidt submodules of the Hardy space over the bidisk: an approach via operator model theory}

\author{Shuaibing Luo}
\address{School of Mathematics, Hunan University, Changsha 410082, PR China}
\email{sluo@hnu.edu.cn}

\author{Rongwei Yang}
\address{Department of Mathematics and Statistics, University at Albany (SUNY), Albany NY 12222}
\email{ryang@albany.edu}

\author{Chao Zu}
\address{School of Mathematical Sciences, Dalian University of Technology, Dalian 116024, PR China}
\email{zuchao@dlut.edu.cn}

\subjclass[2020]{Primary 47A15, 47B35; Secondary 30H10, 30H20}
\keywords{Hardy space over the bidisk, fringe operator, Hilbert--Schmidt submodule, $C_0$ contraction, Mahler measure, Bergman invariant subspace}

\begin{abstract}
We develop a model-theoretic approach to Hilbert--Schmidt submodules of the Hardy space $\Hil$.
The fringe operator of a submodule $\cM$ decomposes canonically into a strongly stable part $B$ and a quotient that is a quasiaffine transform of the unilateral shift.
We show that $\cM$ is Hilbert--Schmidt if and only if $B$ is a weak contraction of class $C_0$.
For finitely generated submodules this reduces to $B\in C_0$, and also to the fringe space having rank one as a module over $H^\infty(\D)$.

Every principal submodule $\cM=[f]$ is Hilbert--Schmidt, and the cross-commutator $X_\cM$ of the restricted coordinate shifts satisfies the Fredholm determinant formula
\[
\det\bigl(I-X_\cM^*X_\cM\bigr)=\frac{\Mah(f)^2}{\dist(f,\,z\cM+w\cM)^2},
\]
where $\Mah(f)$ is the Mahler measure of $f$.
We also show that the closed sum of two Hilbert--Schmidt submodules with nonzero intersection is Hilbert--Schmidt, that every zero-based submodule is Hilbert--Schmidt, and that every finitely generated submodule containing a nonzero bounded analytic function is Hilbert--Schmidt.
We also study the minimal function of $B$, which is the minimal division multiplier of the submodule. For submodules generated by polynomials it is a finite Blaschke product whose zeros are determined by the generators. For INS submodules $p(z)H^2+q(w)H^2$ it equals $q$ or $1$, according as $p(0)=0$ or not.

In the opposite direction, we construct a two-generated submodule whose cross-commutator has essential norm one, with both generators arbitrarily close to the constant function $1$.
This disproves the well-known conjecture that every finitely generated submodule is Hilbert--Schmidt.
\end{abstract}

\maketitle

\section{Introduction}\label{sec:intro}

\subsection{Background}
Let $H=\Hil$ be the Hardy space over the bidisk and let $M_z,M_w$ be multiplication by the coordinate functions.
A \emph{submodule} is a closed subspace $\cM\subseteq H$ invariant under $M_z$ and $M_w$.
In one variable, Beurling's theorem \cite{Beu49} describes all invariant subspaces of the shift; in two variables no comparable description exists, and submodules of $H$ display a much richer structure \cite{Rud69,AC70,Rudin1985,AgrawalClarkDouglas1986}. The complexity of this structure stimulated extensive research, particularly during the 1990s and early 2000s, when many fundamental results were established that laid the groundwork for subsequent developments in the subject \cite{DouglasPaulsen1989,DouglasYan1990,DouglasYang2000,DouglasPaulsenSahYan1995,ChenGuo2003, Yan99,Yan01,Yang02}.
For a systematic introduction to operator theory on $H^2(\D^2)$ and an overview of its development, we refer the reader to the survey article \cite{Yang2019}.

A fruitful way to measure this structure is through the failure of the restricted shifts
$R_z=M_z|_\cM$ and $R_w=M_w|_\cM$ to doubly commute. Put
\[
X_\cM=[R_z^*,R_w],\qquad
C_\cM=I-R_zR_z^*-R_wR_w^*+R_zR_wR_w^*R_z^*.
\]
We call $X_\cM$ the \emph{cross-commutator} and $C_\cM$ the \emph{core operator} of $\cM$.
Following Guo and Yang \cite{GY04,Yan05}, $\cM$ is called \emph{Hilbert--Schmidt} if $C_\cM$ belongs to the Hilbert--Schmidt class $\HS$; we show in \cref{thm:main-char} that this happens exactly when $X_\cM\in\HS$.

In his work on the Berger--Shaw theorem for the Hardy module over the bidisk, Yang proved that submodules generated by finitely many polynomials are Hilbert--Schmidt, and conjectured that every finitely generated submodule is Hilbert--Schmidt \cite{Yan99}.
\begin{conjecture}[\cite{Yan99}]\label{yanghssubmod}
Let $M \subseteq H^2(\D^2)$ be a nonzero finitely generated submodule. Then $M$ is Hilbert--Schmidt.
\end{conjecture}
He later asked whether the weaker condition
\begin{equation}\label{eq:yang-condition}
\dim \cM\ominus(z\cM+w\cM)<\infty
\end{equation}
already suffices \cite[Conjecture~5.3]{Yan05}.
Positive answers are known for several classes of finitely generated submodules: those containing a nonzero polynomial \cite{WZZ24}, and those containing $z-\varphi(w)$ or, more generally, $\theta(z)-\varphi(w)$ for finite Blaschke products $\theta,\varphi$ \cite{LIY18,ZYL23}.
These results, however, rely on the special form of the generators and do not reveal what obstructs Hilbert--Schmidtness in general.

The purpose of this paper is to identify this obstruction using the Sz.-Nagy--Foia\c{s} model theory of contractions, and to exploit the resulting characterization in both directions: to prove that large classes of submodules are Hilbert--Schmidt, and to construct finitely generated submodules that are not.
In particular, we resolve Conjecture \ref{yanghssubmod} in the negative.

\subsection{The contraction-theoretic characterization}
Our main tool is the \emph{fringe operator}
\[
T=P_{\cM\ominus z\cM}R_w|_{\cM\ominus z\cM},
\]
which is multiplication by $w$ on the quotient module $\cM/z\cM$.
After dividing out the largest power of $z$ common to all elements of $\cM$ (which does not change any of the operators above up to unitary equivalence), we may assume that the evaluation map
\[
E\colon H\to H^2(\D),\qquad Ef=f(0,\cdot\,),
\]
does not vanish on $\cM$. We then put
\[
K=(\cM\cap zH)\ominus z\cM,\qquad B=T|_K .
\]
We show (\cref{prop:strong-stability}) that $K$ is precisely the subspace of vectors $x$ with $T^nx\to0$, and that the compression of $T$ to $K^\perp$ is a quasiaffine transform of the unilateral shift of multiplicity one.
Thus $T$ splits canonically into a $C_{00}$ part $B$ and a shift-like part, and only the former can obstruct the Hilbert--Schmidt property.

\begin{maintheorem}[\cref{thm:main-char}]\label{thmA}
Let $\cM\neq\{0\}$ be a submodule with $E\cM\neq\{0\}$. Then $\cM$ is Hilbert--Schmidt if and only if $X_\cM\in\HS$, if and only if $B$ is a weak contraction of class $C_0$. In this case $T$ is Fredholm of index $-1$ and $\|C_\cM\|_{\HS}^2=1+2\|X_\cM\|_{\HS}^2$.
\end{maintheorem}

For finitely generated submodules, the trace-class requirement hidden in the word ``weak'' is automatic, and the characterization takes an algebraic form.
Let $\cR=H^\infty(\D)$ act on $W=\cM\ominus z\cM$ through the $H^\infty$ functional calculus of $T$.

\begin{maintheorem}[\cref{thm:fg-char,prop:rank}]\label{thmB}
Let $\cM=[f_1,\dots,f_r]$ with $Ef_1\neq0$. The following are equivalent:
\begin{enumerate}[label=\textup{(\roman*)}]
\item $\cM$ is Hilbert--Schmidt;
\item $B$ is of class $C_0$;
\item there is a nonzero $\psi\in H^\infty(\D)$ with $\psi(w)\,(\cM\cap zH)\subseteq z\cM$;
\item $W$ has rank one as an $\cR$-module;
\item the torsion submodule of $W$ is exactly $K$.
\end{enumerate}
\end{maintheorem}

Condition (iii) is a division property: multiplying by a single function of $w$ makes every element of $\cM$ that is divisible by $z$ in $H$ also divisible by $z$ inside $\cM$.

\subsection{Principal submodules and prediction theory}
For principal submodules we obtain a quantitative statement linking the cross-commutator to the Mahler measure of the generator,
\[
\Mah(f)=\exp\int_{\T^2}\log|f^*|\,dm .
\]

\begin{maintheorem}[\cref{thm:principal}]\label{thmC}
Let $f\in H$ be nonzero, $\cM=[f]$, and $\delta_f=\dist(f,z\cM+w\cM)^2$. Then $\cM$ is Hilbert--Schmidt, $\delta_f>0$, and
\[
\det\bigl(I-X_\cM^*X_\cM\bigr)=\frac{\Mah(f)^2}{\delta_f}.
\]
Consequently
\[
\|X_\cM\|^2\le 1-\frac{\Mah(f)^2}{\delta_f},
\qquad
\|X_\cM\|_{\HS}^2\le\log\frac{\delta_f}{\Mah(f)^2}\le\log\frac{\|f\|^2}{\Mah(f)^2}.
\]
\end{maintheorem}

The proof compares finite Gram determinants along the orbit of a cyclic vector of $T$ with two prediction errors: one is computed by the Helson--Lowdenslager prediction theorem on $\T^2$ \cite{HL58}, the other is exactly $\delta_f$.
For homogeneous generators the formula reduces to the Szeg\H{o}--Verblunsky product for orthogonal polynomials on the unit circle (\cref{rem:principal-examples}), so \cref{thmC} may be viewed as a multivariable extension of the link between Szeg\H{o} theory and the numerical invariants of homogeneous submodules found in \cite{LZ26}.

\subsection{Further Hilbert--Schmidt submodules}
\Cref{thmA,thmC} combine well with sums.

\begin{maintheorem}[\cref{thm:sum,cor:graph,cor:bounded,cor:zero-based}]\label{thmD}
\leavevmode
\begin{enumerate}[label=\textup{(\roman*)}]
\item If $\cM_1,\cM_2$ are Hilbert--Schmidt and $\cM_1\cap\cM_2\neq\{0\}$, then $\overline{\cM_1+\cM_2}$ is Hilbert--Schmidt.
\item Every finitely generated submodule containing a nonzero bounded analytic function is Hilbert--Schmidt.
\item Every submodule generated by finitely many functions in $H^4(\D^2)$ is Hilbert--Schmidt.
\item For every set $Z\subseteq\D^2$, the zero-based submodule $\{f\in H: f|_Z=0\}$ is Hilbert--Schmidt.
\end{enumerate}
\end{maintheorem}

Part (ii) contains the results of \cite{LIY18,WZZ24,ZYL23} mentioned above, and part (iv) confirms a conjecture of Qin and Yang \cite{QY17}.

The same intertwining argument also reveals a connection
between the Hilbert--Schmidt property and the lattice of
submodules. We show that whenever $\mathcal N$ is a maximal proper
submodule of $\mathcal M$, the two submodules are
simultaneously Hilbert--Schmidt or simultaneously
non-Hilbert--Schmidt, regardless of the dimension of
$\mathcal M/\mathcal N$
(\cref{thm:hs-maximal}).
In particular, every maximal proper submodule of
$H^2(\mathbb D^2)$ is Hilbert--Schmidt.
Consequently, any two nested submodules with different
Hilbert--Schmidt properties admit a strictly intermediate
submodule.

\subsection{Minimal functions}
When $\cM$ is Hilbert--Schmidt, the set of division multipliers in \cref{thmB}(iii) is $m_BH^\infty(\D)\setminus\{0\}$, where $m_B$ is the minimal function of $B$. In \cref{sec:minimal} we study how $m_B$ depends on a generating set. If $b\in\cM$ is bounded and $Eb\neq0$, then $m_B$ divides the inner factor of $Eb$. The zeros of $m_B$, with multiplicities, are read off from the dimensions $\dim\cM\ominus(z\cM+(w-\lambda)^n\cM)$. Combining the two gives the following.

\begin{maintheorem}[\cref{thm:min-polynomial,cor:principal-min,prop:INS}]\label{thmF}
\leavevmode
\begin{enumerate}[label=\textup{(\roman*)}]
\item If $\cM=[f_1,\dots,f_r]$ is generated by polynomials, then $m_B$ is a finite Blaschke product whose zeros lie among the zeros in $\D$ of $\gcd_jEf_j$, and $\dim K\le(r-1)\deg m_B$. In particular $m_B$ is rational.
\item If $\cM=[f]$ is principal, then $m_B$ has no zeros in $\D$; if moreover $f$ is a polynomial, then $K=\{0\}$.
\item For the INS submodule $\cM=p(z)H+q(w)H$, $m_B=q$ if $p(0)=0$ and $m_B=1$ otherwise. In particular $m_B$ need not be rational for bounded generators.
\end{enumerate}
\end{maintheorem}

\subsection{Finite generation is not sufficient}
Despite these positive results, finite generation does not imply Hilbert--Schmidtness.
To detect the failure we use the sequence
\[
d_n(\cM)=\dim \cM\ominus(z\cM+w^n\cM),\qquad n\ge1,
\]
where $d_1(\cM)$ is the quantity in \eqref{eq:yang-condition}.
For a nonzero Hilbert--Schmidt submodule, the Jordan model $\bigoplus_j S_{\theta_j}$ of $B$ determines this sequence:
\[
d_n(\cM)=n+\sum_j\min\{n,m_j\},\qquad m_j=\ord_0\theta_j
\]
(\cref{thm:dn}); in particular $d_n(\cM)-n$ is eventually constant.
On the other hand, $d_n(\cM)\le rn$ whenever $\cM$ has $r$ generators.

\begin{maintheorem}[\cref{thm:example}]\label{thmE}
For every $\varepsilon>0$ there is $F\in H$ with $F(0,0)=1$ and $\|F-1\|<\varepsilon$ such that, with $G(z,w)=F(z,-w)$, the submodule $\cM=[F,G]$ satisfies:
\begin{enumerate}[label=\textup{(\roman*)}]
\item $d_n(\cM)=2n$ for all $n\ge1$; in particular $\cM$ is not Hilbert--Schmidt;
\item $[F]\cap[G]=\{0\}$ and $\cM\cap H^\infty(\D^2)=\{0\}$;
\item \(z\cM+w\cM\) is not closed and
\(\|X_\cM\|_{\rm e}=\|X_\cM\| = \|C_\cM\|_{\rm e}=\|C_\cM\| = 1\).
\end{enumerate}
\end{maintheorem}

Since $d_1(\cM)=2$, this answers both of Yang's questions in the negative (see \cref{rem:algebraic-quotient} for a comment on the algebraic quotient).
Moreover, perturbing the generating family $\{1,1\}$ of $H$ by an arbitrarily small amount can produce a submodule whose cross-commutator is as far from compact as possible.

The construction exploits a basic difference between the Hardy and Bergman shifts: every nonzero invariant subspace of the Hardy shift has a one-dimensional wandering subspace, while the Bergman shift has invariant subspaces whose wandering subspaces have dimension two \cite{ABFP85,Hed93,HRS96}.
Restricting to a dense family of diagonals $\{w=\tau z\}$, we impose on $F$ and $G$ constraints that force them to behave, on each diagonal, like two independent generators of such a Bergman subspace.

\subsection{Organization}
\Cref{sec:prelim} collects background on $\Hil$ and on the Sz.-Nagy--Foia\c{s} theory of contractions, together with a lemma on trace-class defects of triangular operators.
\Cref{sec:char} analyzes the fringe operator and proves \cref{thmA}.
\Cref{sec:principal} treats principal submodules and proves \cref{thmC}.
\Cref{sec:fg} treats finitely generated submodules and proves \cref{thmB}.
\Cref{sec:further} proves \cref{thmD}.
\Cref{sec:dimensions} computes $d_n(\cM)$ for Hilbert--Schmidt submodules.
\Cref{sec:minimal} studies minimal functions and proves \cref{thmF}.
\Cref{sec:example} constructs the example of \cref{thmE}.

\section{Preliminaries}\label{sec:prelim}

\subsection{The Hardy space over the bidisk}\label{subsec:hardy}
Let $\D$ be the open unit disk and $\T$ its boundary, and let $m$ denote normalized Haar measure on $\T$ or on $\T^2$, according to context.
For $0<p<\infty$, the Hardy space $H^p(\D^2)$ consists of the holomorphic functions $f$ on $\D^2$ with
\[
\|f\|_{H^p}^p=\sup_{0<r<1}\int_{\T^2}|f(r\zeta,r\eta)|^p\,dm(\zeta,\eta)<\infty,
\]
and $H^\infty(\D^2)$ is the algebra of bounded holomorphic functions on $\D^2$.
The space $H=\Hil$ consists of the functions $f(z,w)=\sum_{j,k\ge0}a_{jk}z^jw^k$ with $\|f\|^2=\sum_{j,k}|a_{jk}|^2<\infty$.
Via boundary values, $H$ is identified with the closed subspace of $L^2(\T^2)$ spanned by $\{z^jw^k:j,k\ge0\}$; we write $f^*$ for the boundary function of $f$.
We shall use the identifications
\[
H=H^2(\D_z)\otimes H^2(\D_w)=H^2\bigl(\D_w;H^2(\D_z)\bigr).
\]
For background on Hardy spaces over the polydisk see \cite{Rud69}.

The operators $M_z,M_w$ of multiplication by the coordinates are commuting pure isometries with $M_z^*M_w=M_wM_z^*$.
A \emph{submodule} is a closed subspace $\cM\subseteq H$ invariant under $M_z$ and $M_w$. 
For $f_1,\dots,f_r\in H$ we write
\[
[f_1,\dots,f_r]=\clspan\{pf_j: p\in\C[z,w],\ 1\le j\le r\};
\]
such submodules are \emph{finitely generated}, and \emph{principal} if $r=1$.
For a submodule $\cM$ we write
\[
R_z=M_z|_\cM,\quad R_w=M_w|_\cM,\qquad
S_z=P_{\cM^\perp}M_z|_{\cM^\perp},\quad S_w=P_{\cM^\perp}M_w|_{\cM^\perp};
\]
the operators $S_z,S_w$ are multiplication by the coordinates on the quotient module $H/\cM$.

\begin{lemma}\label{lem:multiplier}
Every submodule $\cM$ is invariant under multiplication by every $b\in H^\infty(\D^2)$.
\end{lemma}

\begin{proof}
For $0<\rho<1$ the dilate $b_\rho(z,w)=b(\rho z,\rho w)$ is a uniform limit of polynomials on $\overline{\D}^2$, so $b_\rho\cM\subseteq\cM$.
For a polynomial $u$ we have $b_\rho u\to bu$ in $H$ as $\rho\to1$, and $\|b_\rho\|_\infty\le\|b\|_\infty$; by uniform boundedness, $b_\rho u\to bu$ for every $u\in H$.
\end{proof}

\begin{definition}\label{def:normalized}
Let
\[
E\colon H\to H^2(\D),\qquad (Ef)(w)=f(0,w),
\]
be evaluation at $z=0$. Every nonzero submodule $\cM$ can be written uniquely as $\cM=z^\ell\cM_0$ with $\ell\ge0$ and $E\cM_0\neq\{0\}$.
Multiplication by the inner function $z^\ell$ is a unitary module isomorphism $\cM_0\to\cM$, and therefore preserves, up to unitary equivalence, the core operator, the cross-commutator and the fringe operator introduced below.
We call $\cM$ \emph{normalized} if $E\cM\neq\{0\}$. Unless stated otherwise, all nonzero submodules are assumed to be normalized.
\end{definition}

\subsection{Contractions}\label{subsec:contractions}
Let $\cH$ be a separable Hilbert space. For a contraction $T$ on $\cH$ we write
\[
\Delta_T=I-T^*T,\qquad \Delta_{T^*}=I-TT^*,
\]
for the squares of its defect operators.
We write $\mathcal{S}_p$ for the Schatten class of order $p$; thus $\TC$ is the trace class and $\HS$ the Hilbert--Schmidt class. Traces of positive operators are understood in the extended sense.

\subsubsection*{Classes of contractions}
Following Sz.-Nagy and Foia\c{s} \cite{SNF10}, $T$ is of class $C_{0\cdot}$ if $T^nx\to0$ for every $x\in\cH$, and of class $C_{1\cdot}$ if $\lim_n\|T^nx\|>0$ for every nonzero $x$.
We write $T\in C_{\cdot\beta}$ if $T^*\in C_{\beta\cdot}$, and $C_{\alpha\beta}=C_{\alpha\cdot}\cap C_{\cdot\beta}$.
Unilateral shifts are of class $C_{10}$.
A contraction is \emph{completely nonunitary} (c.n.u.) if it has no nonzero reducing subspace on which it is unitary; every contraction in $C_{0\cdot}$ or $C_{\cdot0}$ is c.n.u.
A c.n.u.\ contraction $T$ has a contractive $H^\infty(\D)$ functional calculus $\varphi\mapsto\varphi(T)$ extending the polynomial calculus, and $\varphi_\rho(T)\to\varphi(T)$ strongly as $\rho\to1$, where $\varphi_\rho(\lambda)=\varphi(\rho\lambda)$ \cite[Chapter~III]{SNF10}.
A c.n.u.\ contraction is of class $C_0$ if $\varphi(T)=0$ for some nonzero $\varphi\in H^\infty(\D)$. Every $C_0$ contraction is of class $C_{00}$, but not conversely.
A contraction is \emph{weak} if $\sigma(T)\not\supseteq\D$ and $\Delta_T\in\TC$; a $C_0$ contraction is weak if and only if $\Delta_T\in\TC$ \cite{BV77,SNF10}.
By convention, the operator on the zero space is a weak contraction of class $C_0$ with empty Jordan model.

\subsubsection*{Quasiaffinities and Jordan models}
A \emph{quasiaffinity} is an injective bounded operator with dense range.
If $XT_1=T_2X$ for a quasiaffinity $X$ we write $T_1\prec T_2$ and call $T_1$ a quasiaffine transform of $T_2$; if also $T_2\prec T_1$, then $T_1$ and $T_2$ are \emph{quasisimilar}, $T_1\sim T_2$.

For an inner function $\theta$, let $K_\theta=H^2(\D)\ominus\theta H^2(\D)$ and $S_\theta=P_{K_\theta}M_\lambda|_{K_\theta}$.
Every $C_0$ contraction on a separable space is quasisimilar to a unique \emph{Jordan model}
\[
J=\bigoplus_{j\ge1}S_{\theta_j},\qquad \theta_{j+1}\mid\theta_j \text{ for all } j,
\]
\cite[Chapter~X]{SNF10} or \cite{Clo15}. If $T$ has finite cyclic multiplicity $n$, then $\theta_j=1$ for $j>n$ \cite[X.5.6]{SNF10}.
For nonconstant inner $\theta$, $\Delta_{S_\theta}$ has rank one and $\tr\Delta_{S_\theta}=1-|\theta(0)|^2$; hence
\begin{equation}\label{eq:trace-jordan}
\tr\Delta_J=\sum_{j\ge1}\bigl(1-|\theta_j(0)|^2\bigr).
\end{equation}

\subsubsection*{Fredholm contractions}
A bounded operator $T$ is Fredholm if its range is closed and $\ker T$, $\ker T^*$ are finite-dimensional; its index is $\ind T=\dim\ker T-\dim\ker T^*$.
By Atkinson's theorem, $T$ is Fredholm whenever $\Delta_T$ and $\Delta_{T^*}$ are compact \cite[Theorem~1.4.16]{Mur90}; see also \cite{Con90}.
If $T$ is a Fredholm contraction with polar decomposition $T=U|T|$, then $\Delta_{T^*}=P_{\ker T^*}+U\Delta_TU^*$. Consequently $\Delta_T\in\TC$ if and only if $\Delta_{T^*}\in\TC$, and then
\begin{equation}\label{eq:index-trace}
\tr\Delta_{T^*}-\tr\Delta_T=-\ind T.
\end{equation}

\subsection{Trace-class defects}\label{subsec:trace-class}
Quasisimilarity does not in general preserve the trace-class property of defect operators. Within $C_0$, however, it does: by Bercovici and Voiculescu \cite[Lemma~8.4 and Theorem~8.5]{BV77}, a $C_0$ contraction $T$ with Jordan model $J$ satisfies $\Delta_T\in\TC$ if and only if $\Delta_J\in\TC$.
Takahashi and Uchiyama \cite[Theorems~1 and~2]{TU83} proved that a $C_{00}$ contraction with $\Delta_T\in\TC$ is of class $C_0$ and is Fredholm of index zero; then the partial isometry in its polar decomposition extends to a unitary $U$ with $\Delta_{T^*}=U\Delta_TU^*$.
We summarize these facts.

\begin{proposition}[{\cite{BV77,TU83}}]\label{prop:C00}
Let $T$ be a contraction of class $C_{00}$. The following are equivalent:
\begin{enumerate}[label=\textup{(\roman*)}]
\item $\Delta_T\in\TC$;
\item $\Delta_{T^*}\in\TC$;
\item $T$ is of class $C_0$ and its Jordan model $\bigoplus_jS_{\theta_j}$ satisfies $\sum_j(1-|\theta_j(0)|^2)<\infty$.
\end{enumerate}
In this case $T$ is Fredholm of index zero and $\tr\Delta_T=\tr\Delta_{T^*}$.
If $T$ has finite cyclic multiplicity, these conditions are also equivalent to
\begin{enumerate}[label=\textup{(\roman*)},resume]
\item $T$ is of class $C_0$.
\end{enumerate}
\end{proposition}

For contractions of class $C_{10}$, the analogous role is played by quasiaffine transforms of shifts.

\begin{theorem}[{Gamal' \cite[Theorem~3.1 and Corollaries~3.2--3.3]{Gam08}}]\label{thm:gamal}
Let $T$ be a contraction and let $S_n$ be the unilateral shift of multiplicity $n$, $1\le n<\infty$. The following are equivalent:
\begin{enumerate}[label=\textup{(\roman*)}]
\item $T\prec S_n$;
\item $T\in C_{10}$, $\dim\ker T^*=n$, and $\Delta_T\in\TC$;
\end{enumerate}
In this case $T$ is Fredholm, $\Delta_T,\Delta_{T^*}\in\TC$, and $\tr\Delta_{T^*}-\tr\Delta_T=-\ind T=n$.
\end{theorem}

The fringe operators studied below are upper triangular with respect to an invariant subspace. The following elementary lemma tracks the trace-class property of defects through such decompositions.

\begin{lemma}\label{lem:triangular}
Let $T$ be a contraction on $\cH$, let $\cE$ be a closed $T$-invariant subspace, and write
\[
T=\begin{pmatrix}B&L\\0&A\end{pmatrix}\qquad\text{on }\cH=\cE\oplus\cE^\perp.
\]
\begin{enumerate}[label=\textup{(\roman*)}]
\item $P_\cE\Delta_T|_\cE=\Delta_B$ and $P_{\cE^\perp}\Delta_{T^*}|_{\cE^\perp}=\Delta_{A^*}$.
\item $L^*L\le\Delta_A$ and $\tr\Delta_T=\tr\Delta_B+\tr(\Delta_A-L^*L)$. In particular, if $\Delta_A\in\TC$, then $L\in\HS$, and $\Delta_T\in\TC$ if and only if $\Delta_B\in\TC$.
\item If $\Delta_{T^*}\in\TC$ and $A\in C_{00}$, then $A\in C_0$, $\tr\Delta_A=\tr\Delta_{A^*}<\infty$, and $\Delta_T\in\TC$ if and only if $\Delta_B\in\TC$.
\end{enumerate}
\end{lemma}

\begin{proof}
A direct computation gives
\[
\Delta_T=\begin{pmatrix}\Delta_B&-B^*L\\-L^*B&\Delta_A-L^*L\end{pmatrix},
\qquad
\Delta_{T^*}=\begin{pmatrix}\Delta_{B^*}-LL^*&-LA^*\\-AL^*&\Delta_{A^*}\end{pmatrix}.
\]
This implies (i). Since $\Delta_T\ge0$, its lower-right entry is positive, so $L^*L\le\Delta_A$; computing the trace of $\Delta_T$ in an orthonormal basis adapted to $\cE\oplus\cE^\perp$ gives the trace identity, and (ii) follows.
For (iii), part (i) gives $\Delta_{A^*}\in\TC$, so \cref{prop:C00} applied to $A$ yields $A\in C_0$ and $\tr\Delta_A=\tr\Delta_{A^*}<\infty$; now apply (ii).
\end{proof}

\subsection{Gram determinants}\label{subsec:gram}
For vectors $v_1,\dots,v_m$ in a Hilbert space, $\Gram(v_1,\dots,v_m)$ denotes the matrix with $(i,j)$ entry $\ip{v_j}{v_i}$, so that $c^*\Gram(v_1,\dots,v_m)c=\|\sum_jc_jv_j\|^2$ for $c\in\C^m$.
If $\cL=\spn\{v_1,\dots,v_m\}$, then for every vector $y$
\begin{equation}\label{eq:gram}
\det\Gram(v_1,\dots,v_m,y)=\det\Gram(v_1,\dots,v_m)\,\dist(y,\cL)^2,
\end{equation}
and the same holds with $y$ placed first in the list.
Indeed, writing $P_\cL y=\sum_ja_jv_j$ and replacing $y$ by $y-P_\cL y$ changes the Gram matrix $G$ into $R^*GR$ with $R=\left(\begin{smallmatrix}I_m&-a\\0&1\end{smallmatrix}\right)$ and $\det R=1$; the new matrix is block diagonal with blocks $\Gram(v_1,\dots,v_m)$ and $\|y-P_\cL y\|^2$. Permuting the vectors permutes rows and columns simultaneously and does not change the determinant. See \cite[Section~3.6]{Lue69} and, for a related computation with Toeplitz minors, \cite[Section~5]{Lyo03}.

\section{The fringe operator and a characterization of Hilbert--Schmidt submodules}\label{sec:char}

Throughout this section $\cM$ is a nonzero normalized submodule. We write
\[
W=\cM\ominus z\cM,\qquad P=P_W,\qquad T=PR_w|_W,
\]
and call $T$ the \emph{fringe operator} of $\cM$. We identify $W$ with the quotient module $\cM/z\cM$, on which $T$ acts as multiplication by $w$.

\subsection{Core operator, cross-commutator and fringe operator}\label{subsec:core}
Since $w\,z\cM\subseteq z\cM$, we have $PR_w=TP$ on $\cM$; moreover $R_w^*W\subseteq W$, so $T^*=R_w^*|_W$.
The isometry $R_w$ is pure, because $\bigcap_nw^n\cM\subseteq\bigcap_nw^nH=\{0\}$; hence $T^{*n}\to0$ strongly, i.e.\ $T\in C_{\cdot0}$. In particular $T$ is c.n.u.\ and has an $H^\infty$ functional calculus. By \cref{lem:multiplier} and the strong continuity of the functional calculus under radial dilation,
\begin{equation}\label{eq:functional-calculus}
b(T)Pu=P\bigl(b(w)u\bigr)\qquad(u\in\cM,\ b\in H^\infty(\D)),
\end{equation}
since both sides agree for polynomials $b$.

\begin{lemma}\label{lem:core-fringe}
\leavevmode
\begin{enumerate}[label=\textup{(\roman*)}]
\item With respect to $\cM=W\oplus z\cM$,
\begin{equation}\label{eq:XstarX}
X_\cM^*X_\cM=\Delta_T\oplus0 .
\end{equation}
\item $\|X_\cM\|_{\HS}^2=\tr\Delta_T$ and
\begin{equation}\label{eq:core-traces}
\|C_\cM\|_{\HS}^2=\tr\Delta_{T^*}+\tr\Delta_T ,
\end{equation}
where both sides may be infinite.
\end{enumerate}
\end{lemma}

The quantities $\tr\Delta_{T^*}$ and $\tr\Delta_T$ are Yang's numerical invariants $\Sigma_0(\cM)$ and $\Sigma_1(\cM)$ \cite{GY04,LIY18,Yan05}.

\begin{proof}
(i) The operator $X_\cM=R_z^*R_w-R_wR_z^*$ vanishes on $z\cM$, since $R_z^*R_wzu=wu=R_wR_z^*zu$. For $x\in W$ we have $R_z^*x=0$, so $X_\cM x=R_z^*(wx)$ and $\|X_\cM x\|^2=\|P_{z\cM}(wx)\|^2=\|x\|^2-\|Tx\|^2$. Since $\ker X_\cM\supseteq z\cM$, the range of $X_\cM^*X_\cM$ lies in $W$, and polarization gives $\ip{X_\cM^*X_\cM x}{x'}=\ip{\Delta_Tx}{x'}$ for $x,x'\in W$. This proves \eqref{eq:XstarX}.

(ii) The first identity is immediate from (i). Let $V\colon W\to\cM$, $Vx=wx$, and $Q=VV^*$, the projection onto $wW$. Then $T=PV$, so $\Delta_T=V^*(I-P)V$ and $\Delta_{T^*}=P(I-Q)|_W$. One checks $I-R_zR_z^*=P$ and $C_\cM=P-Q$. Since $(P-Q)^2=P(I-Q)P+(I-P)Q(I-P)$,
\[
\|C_\cM\|_{\HS}^2=\|(I-Q)P\|_{\HS}^2+\|(I-P)Q\|_{\HS}^2=\tr\Delta_{T^*}+\tr\Delta_T. \qedhere
\]
\end{proof}

\subsection{The evaluation kernel}\label{subsec:evaluation}
For $x\in W$ we have $Tx-wx=-P_{z\cM}(wx)\in z\cM$, hence
\begin{equation}\label{eq:E-intertwines}
E(Tx)=w\,E(x)\qquad(x\in W).
\end{equation}
Consequently $\ker(E|_W)$ is $T$-invariant. We set
\[
K=\ker(E|_W)=(\cM\cap zH)\ominus z\cM,\qquad B=T|_K,
\]
so that $K$ is identified with $(\cM\cap zH)/z\cM$ and $\cM\cap zH=z\cM\oplus K$.
Since $B^{*n}=P_KT^{*n}|_K\to0$ strongly, $B$ is c.n.u., and $\psi(B)=P_K\psi(w)|_K$ for $\psi\in H^\infty(\D)$ by \eqref{eq:functional-calculus}. Hence
\begin{equation}\label{eq:division}
\psi(B)=0\iff\psi(w)\,(\cM\cap zH)\subseteq z\cM .
\end{equation}
We call a nonzero $\psi\in H^\infty(\D)$ with this property a \emph{division multiplier} for $\cM$.

\begin{lemma}\label{lem:shift-part}
With respect to $W=K\oplus(W\ominus K)$ write
\[
T=\begin{pmatrix}B&L\\0&A\end{pmatrix}.
\]
Then $A\prec S_1$; consequently $A$ is injective and Fredholm of index $-1$, $\Delta_A,\Delta_{A^*}\in\TC$, and $L\in\HS$. In particular $\Delta_T\in\TC$ if and only if $\Delta_B\in\TC$.
\end{lemma}

\begin{proof}
Since $E(z\cM)=0$, we have $EW=E\cM$, and the restriction $E|_{W\ominus K}$ is an injective map with dense range in $\overline{E\cM}$. Because $E$ annihilates $K$, \eqref{eq:E-intertwines} gives $EAx=ETx=wEx$ for $x\in W\ominus K$.
The space $\overline{E\cM}$ is a nonzero $M_w$-invariant subspace of $H^2(\D)$, so by Beurling's theorem \cite{Beu49} the restriction of $M_w$ to it is unitarily equivalent to $S_1$. Hence $A\prec S_1$, and the remaining assertions follow from \cref{thm:gamal} and \cref{lem:triangular}(ii).
\end{proof}

\subsection{Strong stability}\label{subsec:stability}
Let $\cL=L^2(\T;H^2(\D_z))$, which contains $H$ as a closed subspace. For $u\in\cL$ and a.e.\ $\zeta\in\T$ we write $u_\zeta=u(\cdot,\zeta)\in H^2(\D_z)$. For a closed $M_w$-invariant subspace $Y\subseteq H$ put
\[
Y_\infty=\overline{\textstyle\bigcup_{n\ge0}w^{-n}Y}\subseteq\cL.
\]
Since the spaces $w^{-n}Y$ increase and $\dist(w^nu,Y)=\dist(u,w^{-n}Y)$,
\begin{equation}\label{eq:dist-limit}
\lim_{n\to\infty}\dist(w^nu,Y)=\dist(u,Y_\infty)\qquad(u\in\cL).
\end{equation}
If $v\perp Y_\infty$ and $y\in Y_\infty$, the function $\Phi(\zeta)=\ip{v_\zeta}{y_\zeta}_{H^2(\D_z)}$ is integrable and
$\int_\T\Phi(\zeta)\bar\zeta^{\,j}\,dm(\zeta)=\ip{v}{w^jy}=0$ for all $j\in\Z$. Hence
\begin{equation}\label{eq:fiberwise}
v\perp Y_\infty,\ y\in Y_\infty\implies v_\zeta\perp y_\zeta\ \text{for a.e. }\zeta\in\T.
\end{equation}

We also need the quotient of $T$ by the cyclic subspace generated by a single element.
For $g\in\cM$ with $Eg\neq0$, let
\[
\cC_g=\clspan\{T^jPg:j\ge0\},\qquad \cF_g=W\ominus\cC_g,\qquad T_g=P_{\cF_g}T|_{\cF_g}.
\]
If $p$ is a polynomial, then $pg-p(0,w)g\in z[g]\subseteq z\cM$, so $\overline{z\cM+[g]}=z\cM+\clspan\{w^jg\}=z\cM\oplus\cC_g$. Thus $\cF_g$ is identified with $\cM/\overline{z\cM+[g]}$ and $T_g$ with multiplication by $w$ on this quotient.
Since $\cC_g$ is $T$-invariant, $T_g^*=T^*|_{\cF_g}$, so $T_g^{*n}\to0$ strongly.

\begin{lemma}\label{lem:ker-Sz}
The subspace $\ker S_z$ is invariant under $S_w$, and $V_z\colon\ker S_z\to K$, $V_zh=zh$, is a unitary operator satisfying $V_z\,(S_w|_{\ker S_z})=B\,V_z$.
\end{lemma}

\begin{proof}
Since $S_z$ and $S_w$ commute, $\ker S_z$ is $S_w$-invariant. Note that $\ker S_z=\{h\in\cM^\perp: zh\in\cM\}$.
If $h\in\ker S_z$, then $zh\in\cM\cap zH$ and $\ip{zh}{zu}=\ip hu=0$ for $u\in\cM$, so $zh\in K$. Conversely, if $x=zh\in K$, the same identity shows $h\perp\cM$, and $zh\in\cM$ gives $S_zh=0$. Thus $V_z$ is unitary. For $h\in\ker S_z$,
\[
BV_zh=P(wzh)=wzh-P_{z\cM}(wzh)=z\bigl(wh-P_\cM(wh)\bigr)=zP_{\cM^\perp}(wh)=V_zS_wh. \qedhere
\]
\end{proof}

\begin{proposition}\label{prop:strong-stability}
Let $\cM$ be a nonzero normalized submodule. Then
\[
K=\{x\in W:\ \lim_{n\to\infty}\|T^nx\|=0\}.
\]
In particular $B\in C_{00}$. Moreover, $T_g\in C_{00}$ for every $g\in\cM$ with $Eg\neq0$.
\end{proposition}

\begin{proof}
We have seen that $B,T_g\in C_{\cdot0}$; it remains to prove that $B^n\to0$ and $T_g^n\to0$ strongly, and that every $x$ with $T^nx\to0$ lies in $K$.

\emph{Step 1: if $h\in H$ and $zh\in\cM$, then $h\in\cM_\infty$.}
Fix $g\in\cM$ with $Eg\neq0$. For a.e.\ $\zeta$, let $I_\zeta\subseteq H^2(\D_z)$ be the closed $M_z$-invariant subspace generated by $g_\zeta$ and $zh_\zeta$. If $v\perp\cM_\infty$, then \eqref{eq:fiberwise}, applied to the countably many elements $z^jg$, $z^{j+1}h$ of $\cM$, gives $v_\zeta\perp I_\zeta$ for a.e.\ $\zeta$.
By Beurling's theorem $I_\zeta=\theta_\zeta H^2(\D_z)$ for an inner function $\theta_\zeta$. Since $g_\zeta(0)=(Eg)^*(\zeta)\neq0$ for a.e.\ $\zeta$, we get $\theta_\zeta(0)\neq0$; as $zh_\zeta\in\theta_\zeta H^2$, it follows that $h_\zeta\in\theta_\zeta H^2=I_\zeta$. Therefore $v_\zeta\perp h_\zeta$ for a.e.\ $\zeta$, so $v\perp h$. This proves $h\in\cM_\infty$.

\emph{Step 2: $B\in C_{0\cdot}$.} Let $h\in\ker S_z$. Then $zh\in\cM$, so $h\in\cM_\infty$ by Step 1, and by \eqref{eq:dist-limit}
\[
\|S_w^nh\|=\|P_{\cM^\perp}w^nh\|=\dist(w^nh,\cM)\to\dist(h,\cM_\infty)=0 .
\]
By \cref{lem:ker-Sz}, $B^n\to0$ strongly.

\emph{Step 3: the characterization of $K$.} If $T^nx\to0$, then by \eqref{eq:E-intertwines}
$\|Ex\|=\|w^nEx\|=\|ET^nx\|\le\|T^nx\|\to0$, so $x\in K$. The reverse inclusion is Step~2.

\emph{Step 4: $T_g\in C_{0\cdot}$.} Let $Y=\overline{z\cM+[g]}$, a closed submodule, and let $u\in\cM$. For a.e.\ $\zeta$ let $J_\zeta$ be the closed $M_z$-invariant subspace of $H^2(\D_z)$ generated by $g_\zeta$ and $u_\zeta$. If $v\perp Y_\infty$, then since $g\in Y$ and $zu\in Y$, \eqref{eq:fiberwise} gives $v_\zeta\perp g_\zeta$ and $v_\zeta\perp zJ_\zeta$ for a.e.\ $\zeta$. Because $g_\zeta(0)\neq0$ a.e., $J_\zeta=zJ_\zeta+\C g_\zeta$, so $v_\zeta\perp J_\zeta\ni u_\zeta$. Hence $v\perp u$, and $u\in Y_\infty$. By \eqref{eq:dist-limit},
\[
\|T_g^n(u+Y)\|=\dist(w^nu,Y)\to\dist(u,Y_\infty)=0. \qedhere
\]
\end{proof}

\begin{remark}\label{rem:asymptotic-limit}
\Cref{prop:strong-stability} shows that $K$, although defined through the evaluation map, is determined by $T$ alone: it is the kernel of the asymptotic limit $Q_T=\slim_{n}T^{*n}T^n$.
With respect to $W=K\oplus K^\perp$,
\[
T=\begin{pmatrix}B&L\\0&A\end{pmatrix},\qquad B\in C_{00},\quad A\prec S_1,
\]
so the fringe operator decomposes canonically into a strongly stable part and a shift-like part. By \cref{lem:shift-part}, the defects of $A$ are always of trace class, so any obstruction to $\Delta_T\in\TC$ lies in $B$.
\end{remark}

\subsection{The main characterization}\label{subsec:main-char}

\begin{theorem}\label{thm:main-char}
Let $\cM$ be a nonzero normalized submodule. The following are equivalent:
\begin{enumerate}[label=\textup{(\roman*)}]
\item $\cM$ is Hilbert--Schmidt;
\item $X_\cM\in\HS$, equivalently, $\Delta_T\in\TC$;
\item $\Delta_B\in\TC$;
\item $\Delta_{B^*}\in\TC$;
\item $B$ is a weak contraction of class $C_0$;
\item $B$ is of class $C_0$ and its Jordan model $\bigoplus_jS_{\theta_j}$ satisfies $\sum_j(1-|\theta_j(0)|^2)<\infty$.
\end{enumerate}
In this case the fringe operator $T$ is Fredholm of index $-1$ and
\begin{equation}\label{eq:core-cross}
\|C_\cM\|_{\HS}^2=1+2\|X_\cM\|_{\HS}^2 .
\end{equation}
\end{theorem}

\begin{proof}
\Cref{lem:core-fringe} gives (i)$\Rightarrow$(ii), and \cref{lem:core-fringe}(ii) together with \cref{lem:shift-part} gives (ii)$\Leftrightarrow$(iii). Since $B\in C_{00}$ by \cref{prop:strong-stability}, \cref{prop:C00} gives the equivalence of (iii)--(vi).

It remains to show (iii)$\Rightarrow$(i). By \cref{prop:C00}, $B$ is Fredholm of index $0$. By \cref{lem:shift-part}, $A$ is Fredholm of index $-1$ and $L\in\HS$, so $T$ is a compact perturbation of $B\oplus A$ and $\ind T=\ind B+\ind A=-1$. Since $\Delta_T\in\TC$, \eqref{eq:index-trace} gives $\Delta_{T^*}\in\TC$ with $\tr\Delta_{T^*}=1+\tr\Delta_T$. Now \cref{lem:core-fringe} yields (i) and \eqref{eq:core-cross}.
\end{proof}

\section{Principal submodules and prediction theory}\label{sec:principal}
The connection between logarithmic integrals and Toeplitz determinants in several variables
has been studied extensively in prediction theory and Szeg\H{o} theory; see, in particular,
\cite{HL58,GLZ24}. In this section, we establish a connection between
the Mahler measure of a generator and the Fredholm determinant of the cross-commutator associated with its principal submodule.

For a principal submodule $\cM=[f]$, the class of $p(z,w)f$ in $\cM/z\cM$ equals that of $p(0,w)f$, so $Pf$ is a cyclic vector for the fringe operator $T$.
By \eqref{eq:XstarX}, the Fredholm determinant of $I-X_\cM^*X_\cM$ equals that of $T^*T$ once $\Delta_T\in\TC$. We compute it by compressing $T^*T$ to the finite-dimensional spaces spanned by initial segments of the orbit of $Pf$.
The result is expressed through two prediction errors: how well the last vector of the orbit is approximated by its predecessors, and how well the first is approximated by its successors.

\subsection{Cyclic contractions}

\begin{lemma}\label{lem:cyclic-det}
Let $S$ be a contraction with cyclic vector $x$, and put $x_j=S^jx$. For $n\ge1$ let
\[
\gamma_n=\dist\bigl(x_n,\spn\{x_0,\dots,x_{n-1}\}\bigr)^2,\qquad
\eta_n=\dist\bigl(x_0,\spn\{x_1,\dots,x_n\}\bigr)^2 .
\]
Both sequences are nonincreasing. If $\gamma=\lim_n\gamma_n>0$, then $\eta=\lim_n\eta_n\ge\gamma$, $\Delta_S\in\TC$, and
\begin{equation}\label{eq:cyclic-det}
\det(S^*S)=\frac{\gamma}{\eta},\qquad \tr\Delta_S\le\log\frac{\eta}{\gamma}.
\end{equation}
\end{lemma}

\begin{proof}
Let $\cE_n=\spn\{x_0,\dots,x_{n-1}\}$ and let $P_n$ be the orthogonal projection onto $\cE_n$. Since $S\cE_n\subseteq\cE_{n+1}$ and $S$ is a contraction,
\[
\gamma_{n+1}^{1/2}=\dist(Sx_n,\cE_{n+1})\le\dist(Sx_n,S\cE_n)\le\dist(x_n,\cE_n)=\gamma_n^{1/2}.
\]
The spaces used to approximate $x_0$ increase with $n$, so $\eta_{n+1}\le\eta_n$.

Assume $\gamma>0$. Then every finite initial segment of the orbit is linearly independent. Let $C_n=P_nS^*S|_{\cE_n}$, and let $U_n$ be the matrix whose columns are the coordinates of $x_0,\dots,x_{n-1}$ in an orthonormal basis of $\cE_n$. Since $Sx_j=x_{j+1}$,
\[
G_n^-:=\Gram(x_0,\dots,x_{n-1})=U_n^*U_n,\qquad
G_n^+:=\Gram(x_1,\dots,x_n)=U_n^*C_nU_n,
\]
so $\det C_n=\det G_n^+/\det G_n^-$. Adjoining $x_n$ to the list for $G_n^-$, respectively $x_0$ to the list for $G_n^+$, and applying \eqref{eq:gram}, we get
\[
\det\Gram(x_0,\dots,x_n)=\gamma_n\det G_n^-=\eta_n\det G_n^+ .
\]
Hence $\det C_n=\gamma_n/\eta_n$.
The eigenvalues of the positive contraction $C_n$ lie in $(0,1]$, so $\eta_n\ge\gamma_n$, and the inequality $1-t\le-\log t$ applied to these eigenvalues gives
\[
\tr\bigl(P_n\Delta_S|_{\cE_n}\bigr)\le\log\frac{\eta_n}{\gamma_n}\le\log\frac{\|x\|^2}{\gamma}.
\]
In an orthonormal basis adapted to the increasing spaces $\cE_n$ (complete, by cyclicity), the left-hand sides are partial sums of the diagonal of the positive operator $\Delta_S$. The uniform bound therefore gives $\Delta_S\in\TC$. Since $P_n\to I$ strongly, $P_n\Delta_SP_n\to\Delta_S$ in trace norm, and $I-P_n\Delta_SP_n=C_n\oplus I_{\cE_n^\perp}$ has Fredholm determinant $\det C_n$. Continuity of the Fredholm determinant in trace norm and passage to the limit in the trace inequality give \eqref{eq:cyclic-det}.
\end{proof}

\subsection{Mahler measure}
For a nonzero $h$ in $H^2(\D)$ or $\Hil$, put
\[
\Mah(h)=\exp\int\log|h^*|\,dm ,
\]
where $m$ is normalized Haar measure on $\T$ or $\T^2$. For polynomials this is the classical Mahler measure. The Mahler measure is closely related to the
asymptotic behavior of Toeplitz determinants through the multivariable Szeg\H{o} limit theorem; see Guo, Li and Zhou \cite{GLZ24}. We first record an elementary property of the
Mahler measure that will be used below.
\begin{lemma}\label{lem:mahler}
Let $h\in\Hil$ be nonzero. Then $\log|h^*|\in L^1(\T^2)$, so $\Mah(h)>0$. If $Eh\neq0$, then $\Mah(h)\ge\Mah(Eh)$.
\end{lemma}

\begin{proof}
In one variable the statement is classical \cite{Dur70}. In two variables, dividing $h$ by the largest power of $z$ dividing it does not change $|h^*|$, so we may assume $Eh\neq0$. For a.e.\ $\zeta\in\T$, Jensen's inequality applied to the slice $h(\cdot,\zeta)$ gives
\[
\log|(Eh)^*(\zeta)|\le\int_\T\log|h^*(z,\zeta)|\,dm(z).
\]
Hence the integral of $\log^-|h^*(\cdot,\zeta)|$ is bounded by that of $\log^+|h^*(\cdot,\zeta)|$ minus $\log|(Eh)^*(\zeta)|$, and both terms are integrable in $\zeta$. Thus $\log|h^*|\in L^1(\T^2)$, and integrating the displayed inequality in $\zeta$ gives $\Mah(h)\ge\Mah(Eh)$.
\end{proof}

\begin{lemma}\label{lem:lower-bound}
Let $x\in W$ with $Ex\neq0$. Then for every monic polynomial $p$,
\begin{equation}\label{eq:lower-bound}
\|p(T)x\|\ge\Mah(Ex)>0 .
\end{equation}
Consequently, for the cyclic contraction $T|_{\cC}$ on $\cC=\clspan\{T^jx\}$, the quantity $\gamma$ of \cref{lem:cyclic-det} satisfies $\gamma\ge\Mah(Ex)^2$, and $\Delta_{T|_\cC}\in\TC$.
\end{lemma}

\begin{proof}
By \eqref{eq:E-intertwines}, $E(p(T)x)=p\,Ex$. If $\deg p=n$, the reversed polynomial $p^\sharp(w)=w^n\overline{p(1/\bar w)}$ has constant term $1$ and $|p^\sharp|=|p|$ on $\T$. Since $E$ is a contraction and the $L^2$ norm dominates the geometric mean,
\[
\|p(T)x\|\ge\|p\,Ex\|_{H^2(\D)}\ge\Mah(p)\Mah(Ex)=\Mah(p^\sharp)\Mah(Ex)\ge|p^\sharp(0)|\,\Mah(Ex)=\Mah(Ex),
\]
where we used Jensen's inequality $\Mah(p^\sharp)\ge|p^\sharp(0)|$. Since $\gamma_n$ is the infimum of $\|p(T)x\|^2$ over monic $p$ of degree $n$, the remaining assertions follow from \cref{lem:cyclic-det}.
\end{proof}

\subsection{The determinant formula}

\begin{theorem}\label{thm:principal}
Let $f\in\Hil$ be nonzero and $\cM=[f]$. Then $\cM$ is Hilbert--Schmidt, the number
\[
\delta_f=\dist(f,z\cM+w\cM)^2
\]
is positive, and
\begin{equation}\label{eq:det-formula}
\det\bigl(I-X_\cM^*X_\cM\bigr)=\frac{\Mah(f)^2}{\delta_f}.
\end{equation}
In particular,
\begin{equation}\label{eq:principal-bounds}
\|X_\cM\|^2\le1-\frac{\Mah(f)^2}{\delta_f}\le1-\frac{\Mah(f)^2}{\|f\|^2},
\qquad
\|X_\cM\|_{\HS}^2\le\log\frac{\delta_f}{\Mah(f)^2}\le\log\frac{\|f\|^2}{\Mah(f)^2}.
\end{equation}
The corresponding bound for $\|C_\cM\|_{\HS}$ follows from \eqref{eq:core-cross}.
\end{theorem}

\begin{proof}
Dividing $f$ by the largest power of $z$ dividing it changes neither $\Mah(f)$, nor $\|f\|$, nor $\delta_f$, and replaces $\cM$ by a unitarily equivalent submodule. We may therefore assume $Ef\neq0$.

Put $x=Pf$, the representative of $f+z\cM$ in $W$. Then $T^jx=P(w^jf)$, $Ex=Ef$, and $x$ is cyclic for $T$. By \cref{lem:lower-bound}, $\gamma\ge\Mah(Ef)^2>0$ and $\Delta_T\in\TC$, so $\cM$ is Hilbert--Schmidt by \eqref{eq:XstarX} and \cref{thm:main-char}. It remains to identify $\eta$ and $\gamma$.

\emph{The backward error $\eta$.} The closed span of $\{T^jx:j\ge1\}$ is $\overline{TW}$. Since $TPu=P(wu)$ for $u\in\cM$,
\[
\eta=\dist(x,TW)^2=\inf_{u\in\cM}\|P(f-wu)\|^2=\inf_{u,v\in\cM}\|f-wu-zv\|^2=\delta_f .
\]
In particular $\delta_f\ge\gamma>0$.

\emph{The forward error $\gamma$.} The number $\gamma_n$ is the infimum of $\|p(T)x\|^2=\|P(p(w)f)\|^2$ over monic polynomials $p$ of degree $n$. Since the functions $zq(z,w)f$ with $q$ a polynomial are dense in $z\cM$,
\[
\gamma_n=\inf\bigl\{\|(p(w)+zq(z,w))f\|^2:\ p\text{ monic},\ \deg p=n,\ q\in\C[z,w]\bigr\}.
\]
Let $d\mu_f=|f^*|^2\,dm$ on $\T^2$. Multiplying by $w^{-n}$ preserves the boundary norm, turns the leading term $w^n$ into $1$, the remaining terms of $p$ into $w^{-n},\dots,w^{-1}$, and the terms of $zq$ into monomials $z^jw^k$ with $j>0$, $k\ge-n$. Hence
\[
\gamma_n=\dist_{L^2(\mu_f)}\bigl(1,\spn\{z^jw^k:(j,k)\in\Lambda_n\}\bigr)^2,
\]
where $\Lambda_n=\{(j,k):j>0,\ k\ge-n\}\cup\{(0,k):-n\le k<0\}$.
The sets $\Lambda_n$ increase to $\Lambda=\{(j,k):j>0\}\cup\{(0,k):k<0\}$, which is a half-plane of $\Z^2$: it is closed under addition and contains exactly one of $\alpha,-\alpha$ for every nonzero $\alpha\in\Z^2$. By the Helson--Lowdenslager prediction theorem \cite[Theorem~1]{HL58}, the squared distance in $L^2(v\,dm)$ from $1$ to the closed span of $\{z^jw^k:(j,k)\in\Lambda\}$ equals $\exp\int\log v\,dm$ for every nonnegative integrable weight $v$. With $v=|f^*|^2$ this gives $\gamma=\Mah(f)^2$.

\emph{Conclusion.} By \eqref{eq:XstarX}, $I-X_\cM^*X_\cM=T^*T\oplus I_{z\cM}$ on $W\oplus z\cM$, so \eqref{eq:cyclic-det} gives \eqref{eq:det-formula} and, since $\|X_\cM\|_{\HS}^2=\tr\Delta_T$ and $\delta_f\le\|f\|^2$, the Hilbert--Schmidt bound in \eqref{eq:principal-bounds}.
Finally, if $s_1\ge s_2\ge\cdots$ are the singular values of the compact operator $X_\cM$, then
$\det(I-X_\cM^*X_\cM)=\prod_k(1-s_k^2)\le1-s_1^2$, which is the operator-norm bound. In particular $\|X_\cM\|<1$.
\end{proof}

\begin{remark}\label{rem:principal-examples}
\leavevmode
\begin{enumerate}[label=\textup{(\alph*)}]
\item If $f$ is homogeneous, its homogeneous components in $z\cM+w\cM$ all have degree larger than $\deg f$, so $\delta_f=\|f\|^2$ and \eqref{eq:det-formula} becomes $\det(I-X_\cM^*X_\cM)=\Mah(f)^2/\|f\|^2$. This recovers the Szeg\H{o}--Verblunsky product for orthogonal polynomials on the unit circle \cite[Corollary~4.4]{LZ26}. For instance, for $f=(z-w)^N$ we have $\Mah(f)=1$ and $\|f\|^2=\binom{2N}{N}$, so the determinant equals $\binom{2N}{N}^{-1}$.
\item If $f(0,0)\neq0$, then $\dim\cM\ominus(z\cM+w\cM)=1$ by cyclicity, this space is spanned by $P_\cM1$, and $\delta_f=|f(0,0)|^2/\|P_\cM1\|^2$.
\item If $c$ is the first nonzero Taylor coefficient of $Ef$ (after normalization), then $\Mah(f)\ge\Mah(Ef)\ge|c|$ by \cref{lem:mahler} and Jensen's formula, which gives explicit lower bounds for the determinant.
\end{enumerate}
\end{remark}

\section{Finitely generated submodules}\label{sec:fg}

By \cref{lem:lower-bound}, an element $g\in\cM$ with $Eg\neq0$ generates a cyclic part of the fringe operator whose defect is of trace class. The next lemma shows that Hilbert--Schmidtness is decided by the quotient $T_g$ of $T$ by this cyclic part (see \cref{subsec:stability}).

\begin{lemma}\label{lem:quotient-criterion}
Let $\cM$ be normalized and $g\in\cM$ with $Eg\neq0$. Then $\cM$ is Hilbert--Schmidt if and only if $T_g$, multiplication by $w$ on $\cM/(z\cM+[g])$, is a weak contraction of class $C_0$.
\end{lemma}

\begin{proof}
With respect to $W=\cC_g\oplus \cF_g$ write
\[
T=\begin{pmatrix}T|_{\cC_g}&L\\0&T_g\end{pmatrix}.
\]
By \cref{lem:lower-bound}, $\Delta_{T|_{\cC_g}}\in\TC$, and by \cref{prop:strong-stability}, $T_g\in C_{00}$.
If $\cM$ is Hilbert--Schmidt, then $\Delta_{T^*}\in\TC$ by \eqref{eq:core-traces}, and \cref{lem:triangular}(iii) shows that $T_g$ is of class $C_0$ with $\Delta_{T_g}\in\TC$.
Conversely, if $T_g$ is a weak $C_0$ contraction, then $\Delta_{T_g}\in\TC$; since also $\Delta_{T|_{\cC_g}}\in\TC$, \cref{lem:triangular}(ii) gives $\Delta_T\in\TC$, and $\cM$ is Hilbert--Schmidt by \eqref{eq:XstarX} and \cref{thm:main-char}.
\end{proof}

For finitely generated submodules, we can take $g$ to be a generator. Evaluation at $z=0$ then determines the coefficients in the relations among the generators.

\begin{theorem}\label{thm:fg-char}
Let $\cM=[f_1,\dots,f_r]$ with $Ef_1\neq0$. The following are equivalent:
\begin{enumerate}[label=\textup{(\roman*)}]
\item $\cM$ is Hilbert--Schmidt;
\item $B$ is of class $C_0$;
\item there is a nonzero $\psi\in H^\infty(\D)$ with $\psi(w)\,(\cM\cap zH)\subseteq z\cM$;
\item there are $b_1,\dots,b_r\in H^\infty(\D)$ with $b_1\neq0$ such that
\begin{equation}\label{eq:relations}
b_1(w)f_j-b_j(w)f_1\in z\cM,\qquad 2\le j\le r;
\end{equation}
\item $T_{f_1}$ is of class $C_0$.
\end{enumerate}
\end{theorem}

\begin{proof}
(i)$\Rightarrow$(ii) is part of \cref{thm:main-char}, and (ii)$\Leftrightarrow$(iii) is \eqref{eq:division}.

(iii)$\Rightarrow$(iv). Let $\psi$ be a division multiplier and $\varphi_j=Ef_j$. Let $a$ be the outer function with boundary modulus $\bigl(1+\sum_j|\varphi_j^*|\bigr)^{-1}$; it exists since $\log(1+\sum_j|\varphi_j^*|)\le\sum_j|\varphi_j^*|$ is integrable. Then $a\varphi_j\in H^2(\D)$ has bounded boundary values, so $a\varphi_j\in H^\infty(\D)$. By \cref{lem:multiplier},
\[
(a\varphi_1)(w)f_j-(a\varphi_j)(w)f_1\in\cM,
\]
and this function vanishes at $z=0$, so it lies in $\cM\cap zH$. Multiplying by $\psi(w)$ gives \eqref{eq:relations} with $b_j=\psi a\varphi_j$; note $b_1\neq0$.

(iv)$\Rightarrow$(v). Modulo $z\cM+[f_1]$, multiplication by $b_1(w)$ annihilates the classes of all generators. These classes form a cyclic family for $T_{f_1}$, so $b_1(T_{f_1})=0$ by \eqref{eq:functional-calculus}.

(v)$\Rightarrow$(i). $T_{f_1}$ is of class $C_{00}$ (\cref{prop:strong-stability}) and has cyclic multiplicity at most $r-1$, so it is weak by \cref{prop:C00}. Now apply \cref{lem:quotient-criterion}.
\end{proof}

\subsection{An algebraic reformulation}
Let $\cR=H^\infty(\D)$, and regard $W$ as an $\cR$-module through the functional calculus of $T$: $b\cdot x=b(T)x$. Let $\mathbb{F}$ be the field of fractions of $\cR$. For an $\cR$-module $\cG$ we write $\rank_\cR\cG=\dim_\mathbb{F}(\mathbb{F}\otimes_\cR\cG)$ and $\Tor_\cR(\cG)$ for its torsion submodule. Since localization is exact, rank is additive on short exact sequences.

The module $H^2(\D)$, with $\cR$ acting by multiplication, is torsion-free of rank one: if $h_1,h_2\in H^2(\D)$ and $a$ is the outer function with $|a^*|=(1+|h_1^*|+|h_2^*|)^{-1}$, then $ah_1,ah_2\in\cR$ and $(ah_2)h_1-(ah_1)h_2=0$.
By \eqref{eq:E-intertwines} and \eqref{eq:functional-calculus}, $E\colon W\to H^2(\D)$ is $\cR$-linear with kernel $K$, so we have an exact sequence of $\cR$-modules
\begin{equation}\label{eq:exact}
0\longrightarrow K\longrightarrow W\xrightarrow{\ E\ }E\cM\longrightarrow0,
\end{equation}
with $E\cM$ a nonzero submodule of $H^2(\D)$. Hence
\begin{equation}\label{eq:rank-additive}
\Tor_\cR(W)\subseteq K\qquad\text{and}\qquad \rank_\cR W=1+\rank_\cR K.
\end{equation}

\begin{proposition}\label{prop:rank}
Let $\cM$ be a nonzero, normalized, finitely generated submodule. The following are equivalent:
\begin{enumerate}[label=\textup{(\roman*)}]
\item $\cM$ is Hilbert--Schmidt;
\item $\rank_\cR W=1$;
\item $\Tor_\cR(W)=K$.
\end{enumerate}
\end{proposition}

\begin{proof}
Write $\cM=[f_1,\dots,f_r]$. Since $E$ is continuous, $E\cM\neq\{0\}$, and polynomial combinations of the $f_j$ are dense in $\cM$, some $Ef_j$ is nonzero; relabel so that $Ef_1\neq0$.

(i)$\Rightarrow$(iii). By \cref{thm:fg-char}, $B\in C_0$, so some nonzero $\psi$ annihilates $K$; thus $K\subseteq\Tor_\cR(W)$, and equality holds by \eqref{eq:rank-additive}.

(iii)$\Rightarrow$(ii). If $K$ is torsion, then $\rank_\cR K=0$ and $\rank_\cR W=1$ by \eqref{eq:rank-additive}.

(ii)$\Rightarrow$(i). Put $x_j=Pf_j$. Since $Ex_1=Ef_1\neq0$ and $H^2(\D)$ is torsion-free, $x_1$ is not a torsion element. As $\rank_\cR W=1$, for each $j\ge2$ there are $c_j,d_j\in\cR$, not both zero, with $c_j\cdot x_j=d_j\cdot x_1$; necessarily $c_j\neq0$. Put $b_1=\prod_{j\ge2}c_j$ and $b_j=d_j\prod_{i\ne1,j}c_i$. Then $b_1\neq0$ and $b_1\cdot x_j=b_j\cdot x_1$, which by \eqref{eq:functional-calculus} says $P\bigl(b_1(w)f_j-b_j(w)f_1\bigr)=0$, that is, \eqref{eq:relations}. \Cref{thm:fg-char} gives (i).
\end{proof}

In particular, for $\cM=[f]$ with $Ef\neq0$ the submodule $\cG=\cR\cdot Pf$ is free of rank one, and the Hilbert--Schmidt property of principal submodules (\cref{thm:principal}) is consistent with the heuristic that a cyclic module has no room for a second independent direction after localization.


\begin{remark}
\label{rem:rank-finite-generation}
The finite generation assumption in
Proposition~\ref{prop:rank}
is only needed for the implication from (ii) to (i).
Indeed, for an arbitrary normalized nonzero
submodule $M$, we have
\[
    M\text{ is Hilbert--Schmidt}
    \ \Longrightarrow\
    K=\operatorname{Tor}_{\mathcal R}(W)
    \ \Longleftrightarrow\
    \operatorname{rank}_{\mathcal R}W=1.
\]

The converse fails in general, even when $B=0$.
Indeed, suppose that $M$ contains $z-w$.
For any $zh\in M\cap zH$, we have
\[
    wh=zh-(z-w)h\in M,
\]
and hence
\[
    w(M\cap zH)\subseteq zM.
\]
By \eqref{eq:division}, this implies that $B=0$.
Consequently,
\[
    K=\operatorname{Tor}_{\mathcal R}(W),
    \qquad
    \operatorname{rank}_{\mathcal R}W=1.
\]
On the other hand, by a result of Luo, Izuchi
and Yang \cite[Theorem~1.1]{LIY18},
a submodule containing $z-w$ is Hilbert--Schmidt
if and only if it is finitely generated.
Since there exist infinitely generated submodules
containing $z-w$, the finite generation assumption
in Proposition~\ref{prop:rank}
cannot be omitted.

This illustrates that, without finite generation,
the algebraic rank-one condition does not capture
the trace-class property of the squared defect
of the strongly stable restriction $B$. In this sense, finite generation bridges the gap
between the algebraic rank of the wandering subspace and the Hilbert--Schmidt geometry of the submodule.
\end{remark}


\section{Further classes of Hilbert--Schmidt submodules}\label{sec:further}

\subsection{Sums of submodules}
If two submodules share an element $g$, their quotients by $z$ and $g$ map into the corresponding quotient of their sum. This map has dense range but need not be onto, so we need the following lemma.

\begin{lemma}\label{lem:dense-intertwiner}
Let $T_1$ be a weak contraction of class $C_0$ and $T_2$ a c.n.u.\ contraction, and suppose $YT_1=T_2Y$ for a bounded operator $Y$ with dense range. Then $T_2$ is a weak contraction of class $C_0$.
\end{lemma}

\begin{proof}
The relation $Y\varphi(T_1)=\varphi(T_2)Y$ holds for polynomials, hence for all $\varphi\in H^\infty(\D)$ by strong continuity of the functional calculus under radial dilation. If $\varphi(T_1)=0$, then $\varphi(T_2)Y=0$, and $\varphi(T_2)=0$ since $Y$ has dense range. Thus $T_2\in C_0$.

Let $\bigoplus_jS_{\alpha_j}$ and $\bigoplus_jS_{\beta_j}$ be the Jordan models of $T_1$ and $T_2$, with finite lists extended by the constant $1$. Composing $Y$ with the quasiaffinities implementing the quasisimilarities, we obtain a dense-range operator intertwining the two Jordan models; we keep the notation $T_1=\bigoplus_jS_{\alpha_j}$, $T_2=\bigoplus_jS_{\beta_j}$.

We claim that $\beta_n\mid\alpha_n$ for every $n$. Fix $n$. Since $\alpha_n(S_{\alpha_j})=0$ for $j\ge n$, and the closure of the range of $\alpha_n(S_{\alpha_j})$ is cyclic for $S_{\alpha_j}$ when $j<n$, the restriction of $T_1$ to $\overline{\ran}\,\alpha_n(T_1)$ has cyclic multiplicity at most $n-1$. Since $Y$ maps $\ran\alpha_n(T_1)$ onto a dense subset of $\ran\alpha_n(T_2)$, the restriction of $T_2$ to $\overline{\ran}\,\alpha_n(T_2)$ also has multiplicity at most $n-1$.
On the other hand, for inner $\alpha,\beta$ with greatest common inner divisor $d$, Beurling's theorem gives $\overline{\alpha(S_\beta)K_\beta}=dH^2\ominus\beta H^2$, and multiplication by $d$ identifies the restriction of $S_\beta$ to this space with $S_{\beta/d}$. Hence the restriction of $T_2$ to $\overline{\ran}\,\alpha_n(T_2)$ is unitarily equivalent to $\bigoplus_jS_{\gamma_j}$ with $\gamma_j=\beta_j/\gcd(\beta_j,\alpha_n)$.
In terms of the zero multiplicities and singular measures of inner functions, $\gamma_j$ corresponds to the positive part of $\beta_j-\alpha_n$, which is monotone in $\beta_j$; so $\gamma_{j+1}\mid\gamma_j$ and $\bigoplus_jS_{\gamma_j}$ is a Jordan model. If $\beta_n\nmid\alpha_n$, then $\gamma_1,\dots,\gamma_n$ are all nonconstant and this Jordan model has multiplicity at least $n$ \cite[Chapter~X]{SNF10}, a contradiction. This proves the claim.

Consequently $|\beta_j(0)|\ge|\alpha_j(0)|$ for all $j$, and
\[
\sum_j\bigl(1-|\beta_j(0)|^2\bigr)\le\sum_j\bigl(1-|\alpha_j(0)|^2\bigr)<\infty .
\]
Since $T_2\in C_0\subseteq C_{00}$, \cref{prop:C00} shows that $T_2$ is weak.
\end{proof}

\begin{theorem}\label{thm:sum}
If $\cM_1$ and $\cM_2$ are Hilbert--Schmidt submodules with $\cM_1\cap\cM_2\neq\{0\}$, then $\overline{\cM_1+\cM_2}$ is Hilbert--Schmidt.
\end{theorem}

\begin{proof}
Choose a nonzero $g\in\cM_1\cap\cM_2$ and put $\cM=\overline{\cM_1+\cM_2}$.

\emph{Case $Eg\neq0$.} Then $\cM_1,\cM_2,\cM$ are normalized. Addition induces a bounded map with dense range
\[
\cM_1/\overline{z\cM_1+[g]}\ \oplus\ \cM_2/\overline{z\cM_2+[g]}\longrightarrow\cM/\overline{z\cM+[g]},
\]
which intertwines multiplication by $w$. By \cref{lem:quotient-criterion}, multiplication by $w$ on each summand is a weak $C_0$ contraction; hence so is their direct sum (its defect is the direct sum of the defects, and the product of the two minimal functions annihilates it). The operator on the target is $T_g$ for $\cM$, which is c.n.u.\ by \cref{prop:strong-stability}. By \cref{lem:dense-intertwiner} it is a weak $C_0$ contraction, and \cref{lem:quotient-criterion} shows that $\cM$ is Hilbert--Schmidt.

\emph{General case.} Choose $a\in\D$ with $g(a,\cdot)\neq0$, let $\phi_a(z)=(a-z)/(1-\bar az)$, and define
\[
(U_au)(z,w)=\frac{\sqrt{1-|a|^2}}{1-\bar az}\,u(\phi_a(z),w).
\]
By a change of variables on the first circle, $U_a$ is a unitary operator on $H$; since $\phi_a$ is an involution and submodules are invariant under bounded multipliers (\cref{lem:multiplier}), $U_a$ maps submodules onto submodules, and $U_a\cM_1\cap U_a\cM_2$ contains $U_ag$, whose restriction to $z=0$ is a nonzero multiple of $g(a,\cdot)$.
For a submodule $\cN$, conjugation by $U_a$ carries $R_z$ on $U_a\cN$ to $\phi_a(R_z)$ on $\cN$ and fixes $R_w$, so by the resolvent identity
\[
U_a^*X_{U_a\cN}U_a=\bigl[\phi_a(R_z)^*,R_w\bigr]=-(1-|a|^2)\,(I-aR_z^*)^{-1}X_\cN(I-aR_z^*)^{-1}.
\]
The outer factors are invertible, so $X_{U_a\cN}\in\HS$ if and only if $X_\cN\in\HS$, and by \cref{thm:main-char} $U_a$ preserves Hilbert--Schmidtness in both directions. Applying the first case to $U_a\cM_1$ and $U_a\cM_2$ and transforming back proves the theorem.
\end{proof}

\begin{corollary}\label{cor:graph}
Let $f_1,\dots,f_r\in H$ be nonzero, and form the graph on $\{1,\dots,r\}$ with an edge between $i$ and $j$ whenever $[f_i]\cap[f_j]\neq\{0\}$. If this graph is connected, then $[f_1,\dots,f_r]$ is Hilbert--Schmidt.
In particular, this holds if $f_j\in H^{p_j}(\D^2)$ with $2\le p_j\le\infty$ and the pairs $\{i,j\}$ with $1/p_i+1/p_j\le1/2$ form a connected graph; for instance, if all $f_j\in H^4(\D^2)$, or if $\sum_j1/p_j\le1/2$.
\end{corollary}

\begin{proof}
Order the vertices along a rooted spanning tree so that each vertex comes after its parent, and add the principal submodules $[f_j]$ in this order. Each $[f_j]$ is Hilbert--Schmidt by \cref{thm:principal}, and at each step the new summand meets its parent's submodule, so \cref{thm:sum} applies.

For the second statement it suffices to show $0\neq f_if_j\in[f_i]\cap[f_j]$ when $1/p_i+1/p_j\le1/2$. Write $f=f_i\in H^p$, $g=f_j\in H^q$. If $q=\infty$, then $fg\in[f]$ by \cref{lem:multiplier}, and multiplying polynomial approximants of $f$ by $g$ gives $fg\in[g]$. If $p,q<\infty$, the dilates $g_\rho$ are bounded, so $fg_\rho\in[f]$, and by H\"older's inequality $\|fg_\rho-fg\|_{H^2}\le\|f\|_{H^p}\|g_\rho-g\|_{H^{s}}\to0$, where $1/p+1/s=1/2$ and $s\le q$. Hence $fg\in[f]$, and by symmetry $fg\in[g]$.
\end{proof}

\subsection{Bounded elements}

\begin{corollary}\label{cor:bounded}
A finitely generated submodule containing a nonzero bounded analytic function is Hilbert--Schmidt. More generally, $\cM=[f_1,\dots,f_r]$ is Hilbert--Schmidt if $b\cM\subseteq[f]$ for some nonzero $f\in\cM$ and some nonzero $b\in H^\infty(\D^2)$.
\end{corollary}

\begin{proof}
For each nonzero generator $f_j$, the product $bf_j$ lies in $[f]\cap[f_j]$. Adjoining $f$ to the list of generators therefore produces a connected graph in \cref{cor:graph}. If $f\in\cM$ is bounded, then $fH\subseteq[f]$ by polynomial approximation, so we may take $b=f$.
\end{proof}

\Cref{cor:bounded} contains the known sufficient conditions for submodules containing a nonzero polynomial \cite[Theorem~5.1]{WZZ24}, the function $z-\varphi(w)$ \cite[Theorem~1.1]{LIY18}, or $\theta(z)-\varphi(w)$ with $\theta,\varphi$ nonconstant finite Blaschke products \cite[Theorem~1.1]{ZYL23}; the last two papers also prove converses in their settings. Principal submodules generated by $q(\theta(z),\varphi(w))$ are studied in \cite{LZY23,ZL25}.

The above result does not extend to the submodule which is not finitely generated. In fact, let $\cL \subseteq A^2(\D)$ be a closed $M_t$-invariant subspace of the Bergman space $A^2(\D)$ with index $\infty$ (\cite{ABFP85,Hed93,HRS96}), and let $\cM \subseteq H$ be a submodule containing $z-w$ with $\cL = \rho_1 \cM$, where $\rho_1 h(t) = h(t,t)$. Then \cite[Lemma 3.10]{LIY18} implies that $\dim \cM / \overline{z\cM + w\cM} = \infty$ and $\cM$ is not finitely generated. Thus by \cite[Theorem 3.13]{LIY18}, $\cM$ is not Hilbert--Schmidt.

On the other hand, there are inner sequence based submodules $\cM$ which are not finitely generated such that $\cM$ are Hilbert--Schmidt. In this case, $\cM$ contains nonzero bounded functions. See for example \cite{SY07, III2}.

\begin{remark}\label{rem:bounded-tests}
\leavevmode
\begin{enumerate}[label=\textup{(\alph*)}]
\item If $bf_j=b_jf_1$ for bounded $b\neq0$, $b_j$ and $f_1\neq0$, then $b\cM\subseteq[f_1]$. This includes the case $f_j=hb_j$ with $h\in H$ and $b_j$ bounded, since then $b_1f_j=b_jf_1$.
\item If $\cM/[f]$ is finite-dimensional for some nonzero $f\in\cM$, then $\cM$ is generated by $f$ and lifts of a basis of the quotient, and the characteristic polynomial $\chi$ of multiplication by $w$ on $\cM/[f]$ satisfies $\chi(w)\cM\subseteq[f]$. So \cref{cor:bounded} applies.
\item Bounded elements also give explicit division multipliers. If $b\in\cM\cap H^\infty(\D^2)$ and $Eb\neq0$, then $(b(0,w)-b(z,w))/z$ is bounded by $2\|b\|_\infty$ by Schwarz's lemma in $z$, and for $zh\in\cM$
\[
b(0,w)h=bh+\frac{b(0,w)-b(z,w)}{z}\,zh\in\cM,
\]
since $bH\subseteq[b]\subseteq\cM$. Thus $Eb$ is a division multiplier. More generally, if $b\cM\subseteq[f]$ with $f\in\cM$, $Eb\neq0$, $Ef\neq0$, and $\psi$ is a division multiplier for $[f]$, then $\psi\,Eb$ is a division multiplier for $\cM$: multiply the displayed identity by $\psi(w)$ and use $zbh\in[f]\cap zH$.
\end{enumerate}
\end{remark}

\subsection{Zero-based submodules}

\begin{remark}\label{rem:finite-K}
If $K$ is finite-dimensional, then $B$ is a $C_{00}$ operator on a finite-dimensional space, hence $\Delta_B\in\TC$, and $\cM$ is Hilbert--Schmidt by \cref{thm:main-char}. Since multiplication by $z$ identifies $\ker S_z$ unitarily with $(\cM\cap zH)\ominus z\cM$ (\cref{lem:ker-Sz}), it suffices, even without normalization, that $\ker S_z$ be finite-dimensional: if $\cM$ is normalized this space is $K$, and if $\cM\subseteq zH$ it is all of $W$, so that $C_\cM=P_W-P_{wW}$ has finite rank.
\end{remark}

\begin{proposition}\label{prop:sandwich}
Let $\cN\neq\{0\}$ be a submodule with $\cN\cap zH=z\cN$. Then every submodule $\cM$ with $z\cN\subseteq\cM\subseteq\cN$ is Hilbert--Schmidt.
\end{proposition}

\begin{proof}
Dividing a nonzero element of $\cN$ repeatedly by $z$ stays in $\cN$ and eventually produces an element with nonzero restriction to $z=0$, so $\cN$ is normalized, and its space $K$ is $(\cN\cap zH)\ominus z\cN=\{0\}$. Thus $\cN$ is Hilbert--Schmidt by \cref{thm:main-char}, and so is $z\cN$, which is unitarily equivalent to $\cN$.

Now let $z\cN\subsetneq\cM\subseteq\cN$, and put $U=\cN\ominus z\cN$, $X=\cM\ominus z\cN\neq\{0\}$, $Y=U\ominus X$. Since $\ker E\cap U=U\cap z\cN=\{0\}$, evaluation is injective on $U$; hence $\cM$ is normalized and $\cM\cap zH=z\cN$. Moreover
\[
\cM=X\oplus z\cN,\qquad W=\cM\ominus z\cM=X\oplus zY,\qquad K=(\cM\cap zH)\ominus z\cM=zY.
\]
Let $T_\cN$ be the fringe operator of $\cN$ on $U$. Since $w\cM\subseteq\cM$, $T_\cN$ leaves $X$ invariant, so $Y$ is invariant under $T_\cN^*$. For $y\in Y$, the vector $wzy\in z\cN$ is orthogonal to $X$, and its projection onto $W=X\oplus zY$ is $zP_Y(wy)=zP_YT_\cN y$. Hence multiplication by $z$ identifies $B$ with the compression $P_YT_\cN|_Y$, and $\Delta_{B^*}$ with $P_Y\Delta_{T_\cN^*}|_Y$, which is of trace class because $\cN$ is Hilbert--Schmidt (\cref{lem:core-fringe}). By \cref{prop:strong-stability}, $B\in C_{00}$, so \cref{prop:C00} gives $\Delta_B\in\TC$, and $\cM$ is Hilbert--Schmidt by \cref{thm:main-char}.
\end{proof}

\begin{corollary}\label{cor:zero-based}
For every set $Z\subseteq\D^2$, the submodule $I(Z)=\{u\in H:u|_Z=0\}$ is Hilbert--Schmidt.
\end{corollary}

\begin{proof}
Point evaluations are continuous, so zero-based subspaces are closed submodules. Let $Z'=\{(z,w)\in Z:z\neq0\}$ and $\cN=I(Z')$. Dividing by $z$ preserves vanishing on $Z'$, so $\cN\cap zH=z\cN$; and multiplication by $z$ forces vanishing at the points of $Z$ with $z=0$, so $z\cN\subseteq I(Z)\subseteq\cN$. If $\cN\neq\{0\}$, apply \cref{prop:sandwich}; if $\cN=\{0\}$, then $I(Z)=\{0\}$.
\end{proof}

This confirms the conjecture of Qin and Yang \cite{QY17} that every zero-based submodule is Hilbert--Schmidt. Note that $Z$ is arbitrary; it need not be the zero set of a single function in $H$. For further results on zero-based submodules and fringe operators see \cite{IIY16,QY17}.


\subsection{Maximal submodules}
\label{subsec:hs-maximal}

Let $\mathcal N\subsetneq\mathcal M$ be submodules of
$H=H^2(\mathbb D^2)$. We say that $\mathcal N$ is
\emph{maximal in $\mathcal M$} if there is no submodule
$\mathcal L$ with
$\mathcal N\subsetneq\mathcal L\subsetneq\mathcal M$.
Equivalently, the operators induced by $z$ and $w$ on
$\mathcal M/\mathcal N$ have no nontrivial common closed
invariant subspace. For such a pair, a finite-dimensional
quotient must be one-dimensional, since two commuting
complex matrices have a common eigenvector.
When the quotient is infinite-dimensional, we call the
pair an \emph{infinite-dimensional gap}.

The existence of an infinite-dimensional gap with
$z-w\in\mathcal N$ is equivalent to a negative answer
to the invariant subspace problem on a separable
infinite-dimensional complex Hilbert space.
Indeed, the two induced operators then coincide, giving
a single operator with no nontrivial closed invariant
subspace.
Conversely, a sufficiently small nonzero scalar multiple
of any bounded operator on $\ell^2$ is similar to the
operator induced by the Bergman shift $M_t$ on a quotient
$I/J$ of closed invariant subspaces
\cite[Propositions~2.3 and~3.1]{CCFH26}.
Recall that the diagonal restriction
$\rho_1\colon H\to A^2(\mathbb D)$,
$\rho_1 f(t)=f(t,t)$, is a coisometry with kernel $[z-w]$
and satisfies
$\rho_1 M_z=\rho_1 M_w=M_t\rho_1$.
Thus, for $\mathcal M=\rho_1^{-1}(I)$ and
$\mathcal N=\rho_1^{-1}(J)$, the induced unitary
$\mathcal M/\mathcal N\to I/J$ intertwines both coordinate
operators with the quotient of $M_t$.
This gives the desired gap whenever the original operator
is a counterexample.

Claude (Anthropic) \cite[Theorem~1.1]{ClaudeISP26}
constructed a counterexample on $\ell^2$.
Using the same finite-block method, Chen, Cheng, Fang,
and Hou \cite[Theorem~1.1]{CCFH26} gave an explicit pair
$J\subsetneq I$ for which the quotient operator is
quasinilpotent and has no nontrivial closed invariant
subspace.
By \cite[Theorem~1.3]{CCFH26},
$\dim(I\ominus tI)=\infty$.
Thus $\mathcal M$ is not Hilbert--Schmidt by \cite[Theorem 1.1]{LIY18}.

We now apply \cref{lem:dense-intertwiner} to arbitrary maximal inclusions.
Neither normalization nor finite codimension is required.

\begin{theorem}\label{thm:hs-maximal}
Let $\mathcal N\subsetneq\mathcal M$ be submodules of
$H=H^2(\mathbb D^2)$. If $\mathcal N$ is maximal in $\mathcal M$, then
\[
    \mathcal N \text{ is Hilbert--Schmidt}
    \quad\Longleftrightarrow\quad
    \mathcal M \text{ is Hilbert--Schmidt}.
\]
In particular, every maximal proper submodule of $H$ is
Hilbert--Schmidt.
\end{theorem}

\begin{proof}
Let $Z$ denote multiplication by $z$ on $\mathcal M/\mathcal N$.
For each $a\in\mathbb D$ with $Z\ne aI$, both $\ker(Z-aI)$ and
$\overline{\operatorname{ran}(Z-aI)}$ are submodules of
$\mathcal M/\mathcal N$. By maximality, $Z-aI$ is injective
and has dense range.

Since multiplication by $z$ on $\mathcal M$ is a pure isometry,
$\{0\}\subsetneq z\mathcal M\subsetneq\mathcal M$, so
$\mathcal N\ne\{0\}$. Fix $0\ne g\in\mathcal N$.
We can choose $a\in\mathbb D$ with $g(a,\cdot)\not\equiv0$
and $Z\ne aI$, since the latter condition excludes at most
one point. The unitary $U_a$ from the proof of \cref{thm:sum}
preserves inclusions and Hilbert--Schmidtness. On the transformed
quotient, multiplication by $z$ is unitarily equivalent to
$\varphi_a(Z)=(aI-Z)(I-\overline a Z)^{-1}$.
Since $I-\overline a Z$ is invertible, $\varphi_a(Z)$ is
injective and has dense range. Thus, replacing $\mathcal N,\mathcal M,g$ by their images under
$U_a$, we may assume that $Eg\ne0$ and that
\begin{equation}\label{eq:hs-maximal-quotient}
    \mathcal N\cap z\mathcal M=z\mathcal N,
    \qquad
    \overline{\mathcal N+z\mathcal M}=\mathcal M.
\end{equation}

For $\mathcal L=\mathcal N,\mathcal M$, write
$W_{\mathcal L}=\mathcal L/z\mathcal L$ and let
$T_{\mathcal L}$ be its fringe operator. Write $K_{\mathcal L}$
for the strongly stable subspace of $T_{\mathcal L}$ and
$B_{\mathcal L}=T_{\mathcal L}|_{K_{\mathcal L}}$.
By \eqref{eq:hs-maximal-quotient}, the natural map
\[
    J\colon W_{\mathcal N}\longrightarrow W_{\mathcal M},
    \qquad f+z\mathcal N\longmapsto f+z\mathcal M,
\]
is a quasiaffinity satisfying
$JT_{\mathcal N}=T_{\mathcal M}J$.

Suppose first that $\mathcal M$ is Hilbert--Schmidt.
Since $T_{\mathcal M}^nJx=JT_{\mathcal N}^nx$, we have
$J K_{\mathcal N}\subseteq K_{\mathcal M}$.
The restriction $J_0\colon K_{\mathcal N}\to K_{\mathcal M}$
is injective, so $J_0^*$ has dense range and
\[
    J_0^* B_{\mathcal M}^*=B_{\mathcal N}^*J_0^*.
\]
By \cref{prop:strong-stability}, both $B_{\mathcal M}$ and $B_{\mathcal N}$
belong to $C_{00}$.
By \cref{thm:main-char} and \cref{prop:C00}, $B_{\mathcal M}^*$ is a
weak contraction of class $C_0$. \cref{lem:dense-intertwiner} gives the same
conclusion for $B_{\mathcal N}^*$. Applying \cref{prop:C00}
and \cref{thm:main-char} again, we conclude that $\mathcal N$ is
Hilbert--Schmidt.

Conversely, suppose that $\mathcal N$ is Hilbert--Schmidt.
Since $g\in\mathcal N$, inclusion induces a bounded map
\[
    \widetilde J\colon
    \mathcal N/\overline{z\mathcal N+[g]}
    \longrightarrow
    \mathcal M/\overline{z\mathcal M+[g]}
\]
with dense range by \eqref{eq:hs-maximal-quotient}. It intertwines multiplication by $w$
on the two quotients. By \cref{lem:quotient-criterion}, the operator on the source
is a weak contraction of class $C_0$, while the operator on the
target belongs to $C_{00}$ by \cref{prop:strong-stability}. \cref{lem:dense-intertwiner} and
then \cref{lem:quotient-criterion} show that $\mathcal M$ is Hilbert--Schmidt.

The last assertion follows by taking $\mathcal M=H$, since
the core operator of $H$ has rank one.
\end{proof}

\begin{corollary}\label{cor:hs-adjacent-chain}
Let
\[
    \mathcal M_0\subsetneq\mathcal M_1\subsetneq\cdots
    \subsetneq\mathcal M_n
\]
be a finite chain of submodules of $H$ such that $\mathcal M_j$
is a maximal proper submodule of $\mathcal M_{j+1}$ for each
$0\le j<n$. If one member of the chain is Hilbert--Schmidt,
then so are all the others.

In particular, if $\mathcal N\subsetneq\mathcal M$ and exactly
one of $\mathcal N$ and $\mathcal M$ is Hilbert--Schmidt, then
there exists a submodule $\mathcal L$ such that
\[
    \mathcal N\subsetneq\mathcal L\subsetneq\mathcal M.
\]
\end{corollary}

\begin{proof}
Apply \cref{thm:hs-maximal} to each consecutive pair.
For the second assertion, the absence of an intermediate
submodule would make $\mathcal N$ maximal in $\mathcal M$.
\end{proof}

 \cref{thm:hs-maximal}  shows that every maximal proper
submodule of $H$ is Hilbert--Schmidt. We conjecture that each
such submodule is the kernel of a point evaluation.

\begin{conjecture}\label{conj:maximal-hardy}
If $\mathcal M$ is a maximal proper submodule of $H^2(\mathbb D^2)$,
then
\[
    \dim\bigl(H^2(\mathbb D^2)\ominus\mathcal M\bigr)=1.
\]
\end{conjecture}

In the infinite-dimensional gap obtained above from the Bergman
shift, neither endpoint is Hilbert--Schmidt by
\cref{thm:hs-maximal}. This suggests the following
generalization.

\begin{conjecture}\label{conj:maximal-hs}
Let $\mathcal A$ be a Hilbert--Schmidt submodule of $H^2(\mathbb D^2)$.
If $\mathcal M$ is a maximal proper submodule of $\mathcal A$, then
\[
    \dim(\mathcal A\ominus\mathcal M)=1.
\]
\end{conjecture}

By \cref{thm:hs-maximal}, Conjecture \ref{conj:maximal-hs} is equivalent to the assertion
that neither endpoint of any infinite-dimensional gap in the
submodule lattice of $H$ is Hilbert--Schmidt.

\section{Quotient dimensions at the origin}\label{sec:dimensions}

For a submodule $\cM$ and $n\ge1$ put
\[
d_n(\cM)=\dim\,\cM\ominus\overline{(z\cM+w^n\cM)} .
\]
This number is invariant under unitary module equivalence, so we may assume $\cM$ is normalized.

\subsection{General facts}
Let $x\in W$. Since $Tx-wx\in z\cM$ and $z\cM$ is $M_w$-invariant, induction gives $w^nx-T^nx\in z\cM$. As $w^n\cM=w^nW+zw^n\cM$, it follows that
\[
z\cM+w^n\cM=z\cM\oplus T^nW,
\qquad\text{hence}\qquad
\cM\ominus\overline{(z\cM+w^n\cM)}=W\ominus\overline{T^nW}=\ker T^{*n},
\]
and $d_n(\cM)=\dim\ker T^{*n}$.
If $\cM=[f_1,\dots,f_r]$, then for every polynomial $p$ we have $pf_j\in\spn\{w^kf_j:0\le k<n\}+z\cM+w^n\cM$, so
\[
d_n(\cM)\le rn\qquad(n\ge1).
\]

\begin{remark}\label{rem:algebraic-quotient}
If $d_n(\cM)<\infty$, then the algebraic quotient
$\cM/(z\cM+w^n\cM)$ has dimension $d_n(\cM)$
if and only if $z\cM+w^n\cM$ is closed. Indeed, $z\cM+w^n\cM$ is the range of the bounded operator $(u,v)\mapsto zu+w^nv$, and an operator range of finite algebraic codimension is closed. If $\cM$ is Hilbert--Schmidt, then $T$, and hence $T^n$, is Fredholm (\cref{thm:main-char}), so $T^nW$ is closed and the two notions agree.
In the example of \cref{sec:example}, $z\cM+w\cM$ is not closed, so there $\dim\cM/(z\cM+w\cM)=\infty$ while $d_1(\cM)=2$. Our counterexample to \cite[Conjecture~5.3]{Yan05} therefore concerns condition \eqref{eq:yang-condition} as stated, with the orthogonal complement of the closed subspace.
\end{remark}

\subsection{Hilbert--Schmidt submodules}

\begin{theorem}\label{thm:dn}
Let $\cM\neq\{0\}$ be a normalized Hilbert--Schmidt submodule, and let $\bigoplus_jS_{\theta_j}$ be the Jordan model of $B$. Write $\theta_j(w)=w^{m_j}\tilde\theta_j(w)$ with $\tilde\theta_j(0)\neq0$. Then only finitely many $m_j$ are positive, and
\begin{equation}\label{eq:dn-formula}
d_n(\cM)=n+\sum_j\min\{n,m_j\}\qquad(n\ge1).
\end{equation}
In particular $d_n(\cM)=n+\sum_jm_j$ for all sufficiently large $n$.
\end{theorem}

\begin{proof}
By \cref{thm:main-char}, $B$ is of class $C_0$ with $\sum_j(1-|\theta_j(0)|^2)<\infty$; since every $j$ with $m_j>0$ contributes $1$ to this sum, only finitely many $m_j$ are positive.
Also by \cref{thm:main-char}, $\ind T^n=-n$, so
\[
d_n(\cM)=\dim\ker T^{*n}=n+\dim\ker T^n.
\]
If $T^nx=0$, then $w^nEx=ET^nx=0$, so $Ex=0$ and $x\in K$; hence $\ker T^n=\ker B^n$.
Quasisimilar operators have kernels of the same dimension (the quasiaffinities restrict to injective maps between the kernels), so $\dim\ker B^n=\dim\ker J^n$, where $J=\bigoplus_jS_{\theta_j}$.
For an inner function $\theta$ with $m=\ord_0\theta$, put $d=\gcd(\theta,w^n)=w^{\min\{n,m\}}$. Then
\[
\ker S_\theta^n=(\theta/d)H^2(\D)\ominus\theta H^2(\D)=(\theta/d)K_d,
\]
which has dimension $\min\{n,m\}$. Summing over $j$ gives \eqref{eq:dn-formula}.
\end{proof}

\begin{corollary}\label{cor:dn-differences}
Let $\cM\neq\{0\}$ be Hilbert--Schmidt and set $d_0(\cM)=0$. Then
\[
d_n(\cM)-d_{n-1}(\cM)-1=\#\{j:m_j\ge n\}\qquad(n\ge1).
\]
Thus the sequence of differences $d_n(\cM)-d_{n-1}(\cM)$ is nonincreasing and eventually equal to $1$, and the sequence $(d_n(\cM))_{n\ge1}$ determines the positive orders of vanishing at $0$ of the Jordan factors of $B$, with multiplicities.
\end{corollary}

\begin{example}\label{ex:z-wk}
Let $\cM=[z,w^k]$ with $k\ge1$. Then $\cM$ is Hilbert--Schmidt (\cref{cor:bounded}), $\cM=zH\oplus w^kH^2(\D_w)$ and $z\cM=z^2H\oplus zw^kH^2(\D_w)$, so
\[
W=\spn\{z,zw,\dots,zw^{k-1}\}\oplus w^kH^2(\D_w).
\]
The fringe operator acts as a nilpotent Jordan block of size $k$ on the first summand and as a unilateral shift on the second, so $d_n(\cM)=n+\min\{n,k\}$. Thus $d_n(\cM)=2n$ may persist for any prescribed finite number of levels; for a Hilbert--Schmidt submodule it cannot persist for all $n$.
The submodule constructed in the next section has $d_n(\cM)=2n$ for every $n$.
\end{example}

\section{Minimal functions}\label{sec:minimal}

Let $\cM$ be a nonzero normalized submodule for which $B$ is of class $C_0$; by \cref{thm:main-char,thm:fg-char} this holds whenever $\cM$ is Hilbert--Schmidt, and for finitely generated $\cM$ it is equivalent to it. The \emph{minimal function} $m_B$ of $B$ is the inner function, unique up to a unimodular constant, such that
\[
\{\psi\in H^\infty(\D):\psi(B)=0\}=m_B\,H^\infty(\D)
\]
\cite[Chapter~III]{SNF10}. If $\bigoplus_jS_{\theta_j}$ is the Jordan model of $B$, then $m_B=\theta_1$, and $m_B=1$ exactly when $K=\{0\}$. By \eqref{eq:division}, the nonzero elements of $m_BH^\infty(\D)$ are precisely the division multipliers of $\cM$:
\[
\psi(w)\,(\cM\cap zH)\subseteq z\cM\iff m_B\mid\psi .
\]
Thus $m_B$ is the \emph{minimal division multiplier} of $\cM$. The proof of \cref{thm:fg-char} shows that $m_B$ exists for finitely generated Hilbert--Schmidt submodules, but it does not compute it. In this section we ask to what extent $m_B$ is determined by a generating set $f_1,\dots,f_r$. We obtain an explicit upper bound for bounded generators (\cref{subsec:upper}), an exact description of the zeros of $m_B$ (\cref{subsec:zeros}), a complete answer for polynomial generators up to an algebraic lower bound (\cref{subsec:polynomial}), and explicit formulas for several classes of examples (\cref{subsec:min-examples}).

\subsection{An upper bound from bounded elements}\label{subsec:upper}

\begin{proposition}\label{prop:min-upper}
Let $\cM$ be a nonzero normalized submodule, and let $b\in\cM\cap H^\infty(\D^2)$ with $Eb\neq0$. Then $(Eb)(B)=0$. Consequently $B$ is of class $C_0$, and
\[
m_B\ \Big|\ \gcd\bigl\{\,\text{inner factor of }Eb:\ b\in\cM\cap H^\infty(\D^2),\ Eb\neq0\,\bigr\}.
\]
In particular, if $\cM=[f_1,\dots,f_r]$ with bounded generators, then $m_B$ divides the greatest common inner divisor of the inner factors of the nonzero $Ef_j$.
\end{proposition}

\begin{proof}
By \cref{rem:bounded-tests}(c), $Eb$ is a division multiplier, that is, $(Eb)(B)=0$ by \eqref{eq:division}. Hence $m_B$ divides $Eb$ in $H^\infty(\D)$, and therefore divides its inner factor.
\end{proof}

Both the Blaschke and the singular parts of $m_B$ are controlled by \cref{prop:min-upper}. The bound is attained for the INS submodules of \cref{prop:INS} below, but it can be far from sharp: for $\cM=[z-w]$ it gives $m_B\mid w$, whereas $m_B=1$ (\cref{cor:principal-min}).

\subsection{Change of variable in \texorpdfstring{$w$}{w} and the zeros of \texorpdfstring{$m_B$}{mB}}\label{subsec:zeros}
For $\lambda\in\D$ let $\varphi_\lambda(w)=(\lambda-w)/(1-\bar\lambda w)$ and
\[
(V_\lambda u)(z,w)=\frac{\sqrt{1-|\lambda|^2}}{1-\bar\lambda w}\,u\bigl(z,\varphi_\lambda(w)\bigr).
\]

\begin{lemma}\label{lem:mobius-w}
$V_\lambda$ is a unitary operator on $H$ that maps submodules onto submodules and $r$-generated submodules onto $r$-generated submodules. If $\cM$ is a normalized submodule, then so is $V_\lambda\cM$; its fringe operator is unitarily equivalent to $\varphi_\lambda(T)$, under an equivalence that carries its evaluation kernel onto $K$, and its operator $B$ is unitarily equivalent to $\varphi_\lambda(B)$. If $B\in C_0$ has Jordan model $\bigoplus_jS_{\theta_j}$, the corresponding Jordan model for $V_\lambda\cM$ is $\bigoplus_jS_{\theta_j\circ\varphi_\lambda}$.
\end{lemma}

\begin{proof}
Unitarity follows from a change of variables on the second circle, as for the operator $U_a$ in the proof of \cref{thm:sum}. Since $\varphi_\lambda$ is an involution, $V_\lambda(\varphi_\lambda(w)u)=wV_\lambda u$ and $V_\lambda(zu)=zV_\lambda u$. Using \cref{lem:multiplier}, it follows that $V_\lambda$ maps submodules onto submodules, $[f_1,\dots,f_r]$ onto $[V_\lambda f_1,\dots,V_\lambda f_r]$, and $z\cM$ onto $zV_\lambda\cM$; hence it maps $W$ onto the space $W'=V_\lambda\cM\ominus zV_\lambda\cM$. Moreover $E V_\lambda=V^{(1)}_\lambda E$, where $V^{(1)}_\lambda$ is the analogous unitary on $H^2(\D)$; hence $V_\lambda\cM$ is normalized and $V_\lambda$ maps $K=\ker(E|_W)$ onto the evaluation kernel $K'$ of $V_\lambda\cM$.

Under $V_\lambda$, the operator $R_w$ on $V_\lambda\cM$ corresponds to $\varphi_\lambda(R_w)$ on $\cM$. Since $z\cM$ is invariant under $\varphi_\lambda(R_w)$, compression to $W$ is multiplicative, and $P_W\varphi_\lambda(R_w)|_W=\varphi_\lambda(T)$. Restricting to the invariant subspace $K$ gives $\varphi_\lambda(B)$. Finally, if $B\sim J=\bigoplus_jS_{\theta_j}$, then $\varphi_\lambda(B)\sim\varphi_\lambda(J)$, and $\varphi_\lambda(S_\theta)$ is unitarily equivalent to $S_{\theta\circ\varphi_\lambda}$ \cite[Chapter~III]{SNF10}.
\end{proof}

For $\lambda\in\D$ and $n\ge1$ put
\[
d_n^\lambda(\cM)=\dim\,\cM\ominus\overline{\bigl(z\cM+(w-\lambda)^n\cM\bigr)}=d_n(V_\lambda\cM),\qquad d_0^\lambda(\cM)=0,
\]
where the second equality holds because $\varphi_\lambda^n$ is $(w-\lambda)^n$ times an invertible function in $H^\infty(\D)$. Thus $d_n^0=d_n$.

\begin{proposition}\label{prop:min-zeros}
Let $\cM\neq\{0\}$ be a normalized Hilbert--Schmidt submodule with Jordan model $\bigoplus_jS_{\theta_j}$ for $B$, and let $\lambda\in\D$. Then
\begin{equation}\label{eq:dn-lambda}
d_n^\lambda(\cM)=n+\sum_j\min\{n,\ord_\lambda\theta_j\}\qquad(n\ge1),
\end{equation}
and the order of $m_B$ at $\lambda$ is
\begin{align*}
\ord_\lambda m_B
&=\#\{n\ge1:\ d_n^\lambda(\cM)-d_{n-1}^\lambda(\cM)\ge2\}\\
&=\max\bigl\{k\ge1:\ \exists\,u\in\cM\text{ with }(w-\lambda)^ku\in z\cM\text{ and }(w-\lambda)^{k-1}u\notin z\cM\bigr\},
\end{align*}
where the maximum of the empty set is $0$. Moreover $\#\{j:\theta_j(\lambda)=0\}=d_1^\lambda(\cM)-1$.
\end{proposition}

\begin{proof}
By \cref{lem:mobius-w}, $V_\lambda\cM$ is a normalized Hilbert--Schmidt submodule (\cref{thm:main-char}) whose Jordan factors are $\theta_j\circ\varphi_\lambda$, and $\ord_0(\theta_j\circ\varphi_\lambda)=\ord_\lambda\theta_j$. Moreover, the identity
\[
    \Delta_{\varphi_\lambda(B)}
    =(1-|\lambda|^2)
    (I-\lambda B^*)^{-1}
    \Delta_B
    (I-\overline{\lambda}B)^{-1}
\]
shows that $V_\lambda\cM$ is Hilbert--Schmidt whenever $\cM$ is Hilbert--Schmidt. So \eqref{eq:dn-lambda} is \cref{thm:dn} applied to $V_\lambda\cM$, and the first expression for $\ord_\lambda m_B=\max_j\ord_\lambda\theta_j$ follows from \cref{cor:dn-differences}; taking $n=1$ gives the last assertion.

For the second expression, note that $\ord_\lambda m_B$ is the length of the longest Jordan chain of $J$ at $\lambda$, that is, the least $k$ with $\ker(J-\lambda)^{k}=\ker(J-\lambda)^{k+1}$. Quasisimilar operators have kernels of equal dimension, so the same holds for $B$. If $(T-\lambda)^kx=0$ for some $x\in W$, then $(w-\lambda)^kEx=0$ by \eqref{eq:E-intertwines}, so $x\in K$; hence the Jordan chains of $B$ and $T$ at $\lambda$ coincide. Finally, writing $x=Pu$ with $u\in\cM$, \eqref{eq:functional-calculus} gives $(T-\lambda)^kx=P\bigl((w-\lambda)^ku\bigr)$, which vanishes exactly when $(w-\lambda)^ku\in z\cM$.
\end{proof}

Thus the zeros of $m_B$, with multiplicities, are determined by divisibility relations in $\cM$, or equivalently by the dimensions $d_n^\lambda(\cM)$. The singular inner factor of $m_B$ is invisible to eigenvalues, and \cref{prop:min-upper} is our only general information about it.

\begin{corollary}\label{cor:principal-min}
Let $\cM=[f]$ with $Ef\neq0$. Then $m_B$ has no zeros in $\D$; that is, $m_B$ is a singular inner function (possibly constant). If $f$ is bounded, $m_B$ divides the singular inner factor of $Ef$. If $f$ is a polynomial, then $K=\{0\}$, $m_B=1$, and the fringe operator is a quasiaffine transform of the unilateral shift: $T\prec S_1$.
\end{corollary}

\begin{proof}
$\cM$ is Hilbert--Schmidt by \cref{thm:principal}. Since $V_\lambda\cM$ is principal, $d_1^\lambda(\cM)\le1$, so no $\theta_j$ vanishes at $\lambda$ by \cref{prop:min-zeros}. The second assertion then follows from \cref{prop:min-upper}. If $f$ is a polynomial, the inner factor of $Ef$ is a finite Blaschke product, so the only singular inner function dividing it is constant; hence $m_B=1$ and $K=\{0\}$. In that case $T=A\prec S_1$ by \cref{lem:shift-part}.
\end{proof}

For instance, $[z-w]$ has $K=\{0\}$. We do not know whether there is a principal submodule for which $m_B$ is a nonconstant singular inner function.

\subsection{Polynomial generators}\label{subsec:polynomial}

\begin{theorem}\label{thm:min-polynomial}
Let $\cM=[f_1,\dots,f_r]$ be generated by polynomials, with $Ef_1\neq0$. Let $q=\gcd\{Ef_j:Ef_j\neq0\}\in\C[w]$, and let $b_q$ be the finite Blaschke product whose zeros are the zeros of $q$ in $\D$, with multiplicities. Then:
\begin{enumerate}[label=\textup{(\roman*)}]
\item $m_B$ divides $b_q$; in particular $m_B$ is a finite Blaschke product, hence a rational function;
\item at every $\lambda\in\D$, the operator $B$ has at most $r-1$ Jordan blocks, and at most $r-1$ of the $\theta_j$ are nonconstant;
\item $K$ is finite-dimensional, and $\dim K\le(r-1)\deg m_B\le(r-1)\deg b_q$.
\end{enumerate}
\end{theorem}

\begin{proof}
$\cM$ is Hilbert--Schmidt by \cref{cor:bounded}. (i) By \cref{prop:min-upper}, $m_B$ divides the inner factor of each nonzero $Ef_j$, which is the finite Blaschke product of its zeros in $\D$; the greatest common inner divisor of these is $b_q$.

(ii) The submodule $V_\lambda\cM$ is $r$-generated, so $d_1^\lambda(\cM)\le r$ by the bound $d_n\le rn$ of \cref{sec:dimensions}. By \cref{prop:min-zeros}, at most $r-1$ of the $\theta_j$ vanish at $\lambda$. Each nonconstant $\theta_j$ divides the finite Blaschke product $m_B$ and hence vanishes at some $\lambda\in\D$; since $\theta_j\mid\theta_i$ for $i\le j$, all of $\theta_1,\dots,\theta_j$ then vanish at $\lambda$, so $j\le r-1$.

(iii) By (ii) at most $r-1$ factors $\theta_j$ are nonconstant, each of degree at most $\deg m_B$, so the Jordan model acts on a space of dimension at most $(r-1)\deg m_B$. Quasisimilar operators act on spaces of equal dimension when one of them is finite, since quasiaffinities are injective.
\end{proof}

Thus, for polynomial generators, $B$ is a matrix whose eigenvalues lie among the zeros of $q$ in $\D$. The following lower bound identifies part of this matrix algebraically. Let $I=(f_1,\ldots,f_r)\subseteq\mathbb C[z,w]$
and let
\[
    (I:z)=\{h\in\mathbb C[z,w]:zh\in I\}
\]
be the colon ideal of $I$ with respect to $z$.

\begin{proposition}\label{prop:min-algebraic}
Let $M=[f_1,\ldots,f_r]$ be a submodule generated by
polynomials with $ E f_1\ne 0$, and let
\[
    I=(f_1,\ldots,f_r)\subseteq\mathbb C[z,w],
    \qquad
    (I:z)=\{h\in\mathbb C[z,w]:zh\in I\}.
\]
Then the map
\[
    h\longmapsto zh+zM
\]
induces an isomorphism of $\mathbb C[w]$-modules
\[
    \frac{(I:z)}{(I:z)\cap M}
    \cong
    \frac{M\cap zH}{zM}
    \cong K,
\]
which intertwines multiplication by $w$ with $B$.
In particular, the algebraic quotient on the left
is finite-dimensional, and
\[
    \dim K
    =
    \dim_{\mathbb C}
    \frac{(I:z)}{(I:z)\cap M}.
\]
If $p_{\mathrm{alg}}$ denotes the minimal polynomial
of multiplication by $w$ on this quotient, then
all zeros of $p_{\mathrm{alg}}$ lie in $\mathbb D$, and
\[
    m_B=b_{p_{\mathrm{alg}}}\mid b_q,
\]
where $b_{p_{\mathrm{alg}}}$ is the finite Blaschke
product whose zeros are those of $p_{\mathrm{alg}}$,
counted with multiplicities, and $b_q$ is as in
Theorem~\ref{thm:min-polynomial}.
\end{proposition}

\begin{proof}
If $h\in(I:z)$, then $zh\in I\subseteq M\cap zH$.
Moreover, $zh\in zM$ if and only if $h\in M$.
Thus the map
\[
    h\longmapsto zh+zM
\]
induces an injective $\mathbb C[w]$-module map
\[
    \Phi:
    \frac{(I:z)}{(I:z)\cap M}
    \longrightarrow
    \frac{M\cap zH}{zM}
    \cong K.
\]
Under the identification of $(M\cap zH)/zM$ with $K$,
multiplication by $w$ corresponds to $B$.
Hence $\Phi$ intertwines multiplication by $w$ with $B$.

It remains to prove that $\Phi$ is surjective. Let
\[
    q=\gcd\{ E f_j: E f_j\ne0\}.
\]
By B\'ezout's identity, there exist $a_1,\ldots,a_r\in\mathbb C[w]$ such that
\[
    q=\sum_{j=1}^r a_j E f_j.
\]
Consequently, the polynomial\( g=\sum_{j=1}^r a_j(w)f_j \) belongs to $I$ and satisfies $ E g=q$.

Write\( q=q_{\mathrm{in}}q_{\mathrm{out}},\) where all zeros of $q_{\mathrm{in}}$ lie in
$\mathbb D$ and $q_{\mathrm{out}}$ has no zeros
in $\mathbb D$. Let $x\in M\cap zH$. Since $M=\overline I$ in $H$,
there exists a sequence $(p_n)$ in $I$ such that
$p_n\to x$ in $H$. Since\( E I=q\mathbb C[w],\)
we may write
\[
     E p_n=qh_n,
    \qquad h_n\in\mathbb C[w].
\]
As $\mathcal E x=0$ and $\mathcal E$ is continuous,
we have\[
    qh_n= E p_n\longrightarrow 0
    \quad\text{in }H^2(\mathbb D).
\]
Since $q_{\mathrm{in}}$ is bounded away from zero on $\mathbb T$, it follows that
\[
    \|q_{\mathrm{out}}h_n\|_{H^2(\mathbb D)}
    \leq
    \frac{\|qh_n\|_{H^2(\mathbb D)}}
         {\min_{\zeta\in\mathbb T}
          |q_{\mathrm{in}}(\zeta)|}
    \longrightarrow 0.
\]

Now put
\[
    v_n=q_{\mathrm{out}}(w)p_n
        -gq_{\mathrm{out}}(w)h_n(w).
\]
Then $v_n\in I$ and
\[
     E v_n
    =q_{\mathrm{out}}qh_n
     -qq_{\mathrm{out}}h_n
    =0.
\]
Thus
\[
    v_n\in I\cap z\mathbb C[z,w]=z(I:z).
\]
Moreover, since $g$ and $q_{\mathrm{out}}$ are bounded,
we have
\[
    v_n\longrightarrow q_{\mathrm{out}}(w)x
    \quad\text{in }H.
\]

Let $\mathcal L=\operatorname{ran}\Phi$, regarded as
a subspace of $K$. By Theorem~\ref{thm:min-polynomial},
the space $K$ is finite-dimensional, and hence
$\mathcal L$ is closed. Passing to the quotient
$(M\cap zH)/zM$ in the preceding approximation
therefore gives $q_{\mathrm{out}}(B)K\subseteq\mathcal L$. Since $B$ is a finite-dimensional contraction of class $C_0$, we have $\sigma(B)\subseteq\mathbb D$.
As $q_{\mathrm{out}}$ has no zeros in $\mathbb D$,
the operator $q_{\mathrm{out}}(B)$ is invertible.
Consequently,
\[
    K=q_{\mathrm{out}}(B)K
    \subseteq\mathcal L\subseteq K.
\]
Thus $\mathcal L=K$, proving that $\Phi$ is surjective.

Finally, the module isomorphism shows that
multiplication by $w$ on the algebraic quotient
is similar to $B$. Hence $p_{\mathrm{alg}}$
is precisely the minimal polynomial of $B$,
and all its zeros lie in $\mathbb D$.
The minimal function of a finite-dimensional
$C_0$ contraction is the finite Blaschke product
associated with its minimal polynomial.
Therefore
\(
    m_B=b_{p_{\mathrm{alg}}}\mid b_q,
\)
where the last divisibility follows from
Theorem~\ref{thm:min-polynomial}.
\end{proof}


\begin{remark}
Proposition~\ref{prop:min-algebraic} identifies the
similarity class of the strongly stable restriction
$B$ with the algebraic structure of the colon-ideal
quotient
\[
    \frac{(I:z)}{(I:z)\cap M}.
\]
Thus, for polynomially generated submodules,
both the minimal function of $B$ and its Jordan
structure are encoded in this algebraic quotient.
This provides a link between the operator model
theory of the fringe operator and the algebraic
structure of polynomial ideals.

In view of Proposition~\ref{prop:min-algebraic},
it is natural to seek a purely algebraic
description of
\[
    (I:z)\cap M=(I:z)\cap\overline I.
\]
Such a description, possibly in terms of a
Gr\"obner basis of $I$ and the local structure
of $I$ at its zeros in $\mathbb D^2$,
would provide an effective algebraic method
for computing the Jordan structure of $B$.
\end{remark}


\subsection{Examples}\label{subsec:min-examples}

\subsubsection*{INS submodules}
For inner functions $p$ of $z$ and $q$ of $w$, the \emph{INS submodule} (after Izuchi, Nakazi and Seto \cite{INS04}) is
\[
\cM=p(z)H+q(w)H .
\]
The orthogonal projections onto $p(z)H$ and $q(w)H$ commute, so this sum is closed, $\cM=[p(z),q(w)]$, and
\[
\cM^\perp=\bigl(K_p\otimes H^2(\D_w)\bigr)\cap\bigl(H^2(\D_z)\otimes K_q\bigr)=K_p(z)\otimes K_q(w).
\]
If $q$ is constant then $\cM=H$, so assume $q$ is nonconstant. Since $Eq=q\neq0$, $\cM$ is normalized.

\begin{proposition}\label{prop:INS}
Let $\cM=p(z)H+q(w)H$ with $q$ nonconstant.
\begin{enumerate}[label=\textup{(\roman*)}]
\item If $p(0)\neq0$, then $K=\{0\}$ and $m_B=1$.
\item If $p(0)=0$, then $K=p(z)K_q(w)$, $B$ is unitarily equivalent to $S_q$, and $m_B=q$.
\end{enumerate}
In both cases $\cM$ is Hilbert--Schmidt, and $m_B$ equals the bound of \cref{prop:min-upper} for the generators $p(z),q(w)$. If $p(0)=0$, then $d_n^\lambda(\cM)=n+\min\{n,\ord_\lambda q\}$ for all $\lambda\in\D$.
\end{proposition}

\begin{proof}
On $\cM^\perp=K_p\otimes K_q$ we have $S_z=S_p\otimes I$ and $S_w=I\otimes S_q$, so $\ker S_z=\ker S_p\otimes K_q$. If $h\in K_p$ and $zh\in pH^2$, then $h\in(p/z)H^2\cap K_p$ when $p(0)=0$, and $h\in pH^2\cap K_p=\{0\}$ otherwise. Since $(p/z)H^2\cap K_p=\C\,(p/z)$ when $p(0)=0$, we get $\ker S_z=\{0\}$ in case (i) and $\ker S_z=\C(p/z)\otimes K_q$ in case (ii), with $S_w$ acting as $S_q$ on the latter. \Cref{lem:ker-Sz} gives the description of $K$ and $B$. The operator $S_q$ is a weak $C_0$ contraction with minimal function $q$, so $\cM$ is Hilbert--Schmidt by \cref{thm:main-char}. For the generators $p(z)$ and $q(w)$ we have $E p(z)=p(0)$ and $E q(w)=q$, so the bound of \cref{prop:min-upper} is $1$ in case (i) and $q$ in case (ii). The last assertion follows from \eqref{eq:dn-lambda}.
\end{proof}

In particular $[z,\theta(w)]=zH+\theta(w)H$ has $m_B=\theta$ for every inner $\theta$. Taking $\theta$ singular inner gives a two-generated Hilbert--Schmidt submodule, with bounded generators, whose minimal function is not rational. So the polynomial hypothesis in \cref{thm:min-polynomial} cannot be weakened to boundedness. \Cref{ex:z-wk} is the case $p=z$, $q=w^k$.

Note the asymmetry in \cref{prop:INS}: whether $K$ is nonzero depends only on $p$, while $m_B$ depends only on $q$.

\subsubsection*{Submodules built from a sequence of inner functions in \texorpdfstring{$w$}{w}}

\begin{example}\label{ex:psi-sequence}
Let $(\psi_i)_{i\ge0}$ be inner functions of $w$ with $\psi_{i+1}\mid\psi_i$, and put
\[
\cM=\bigoplus_{i\ge0}z^i\psi_i(w)H^2(\D_w),\qquad u_i=\psi_{i-1}/\psi_i\quad(i\ge1).
\]
This is a normalized submodule, $z\cM=\bigoplus_{i\ge1}z^i\psi_{i-1}H^2(\D_w)$, and
\[
W=\psi_0H^2(\D_w)\oplus\bigoplus_{i\ge1}z^i\psi_iK_{u_i},\qquad K=\bigoplus_{i\ge1}z^i\psi_iK_{u_i}.
\]
For $k\in K_{u_i}$, the component of $w\,z^i\psi_ik$ orthogonal to $z^i\psi_iK_{u_i}$ lies in $z^i\psi_{i-1}H^2\subseteq z\cM$, so $B\cong\bigoplus_{i\ge1}S_{u_i}$. Hence $B$ is always of class $C_0$, being annihilated by $\psi_0/\gcd_i\psi_i$, and
\[
m_B=\operatorname{lcm}_{i\ge1}u_i,\qquad \cM\text{ is Hilbert--Schmidt}\iff\sum_{i\ge1}\bigl(1-|u_i(0)|^2\bigr)<\infty .
\]
The INS submodules with $p=z^N$ are the case $\psi_i=q$ for $i<N$ and $\psi_i=1$ for $i\ge N$, which gives $m_B=q$.
For $\psi_0=w^2$, $\psi_1=w$, $\psi_i=1$ for $i\ge2$, we get $\cM=[w^2,zw,z^2]$ and $u_1=u_2=w$, so $m_B=w$, whereas \cref{prop:min-upper} gives only $m_B\mid w^2$. Here $B=0$ on a two-dimensional space, and $d_n(\cM)=n+2$ for all $n\ge1$.
\end{example}

\begin{remark}\label{rem:min-summary}
The examples show that the bound of \cref{prop:min-upper} can be attained (INS submodules), strict by a power ($[w^2,zw,z^2]$), or strict in the extreme sense that $K=\{0\}$ while the bound is nontrivial ($[z-w]$). In each case the exact value is detected by the dimensions $d_n^\lambda(\cM)$ of \cref{prop:min-zeros}. It would be interesting to compute $m_B$ for sums $\sum_ip_i(z)q_i(w)H$ of more than one INS-type term, and to decide whether the singular inner factor of $m_B$ admits a description in terms of the generators.
\end{remark}

\section{A two-generated submodule whose cross-commutator has essential norm one}\label{sec:example}

In this section we prove \cref{thmE}, which shows that finitely generated submodules need not be Hilbert--Schmidt and disproves Conjecture \ref{yanghssubmod}.

\begin{theorem}\label{thm:example}
For every $\varepsilon>0$ there is $F\in H$ with $F(0,0)=1$ and $\|F-1\|<\varepsilon$ such that, with $G(z,w)=F(z,-w)$ and $\cM=[F,G]$:
\begin{enumerate}[label=\textup{(\roman*)}]
\item $d_n(\cM)=2n$ for all $n\ge1$; consequently $\cM$ is not Hilbert--Schmidt;
\item $[F]\cap[G]=\{0\}$, and $\cM$ contains no nonzero bounded analytic function;
\item \(z\cM+w\cM\) is not closed and
\(\|X_\cM\|_{\rm e}=\|X_\cM\| = \|C_\cM\|_{\rm e}=\|C_\cM\| = 1\).
\end{enumerate}
\end{theorem}

Part (ii) follows from (i): if $[F]\cap[G]\neq\{0\}$, then $\cM$ would be Hilbert--Schmidt by \cref{thm:principal,thm:sum}, and if $\cM$ contained a nonzero bounded function it would be Hilbert--Schmidt by \cref{cor:bounded}. Part (i) implies that $\cM$ is not Hilbert--Schmidt by \cref{thm:dn}, since $d_n(\cM)-n=n$ is unbounded.

Remarkably, both generators can be chosen arbitrarily close to the constant function $1$
in the Hardy norm. Thus, even an arbitrarily small perturbation of a generating family for
the whole Hardy module may produce a submodule whose cross-commutator is maximally
noncompact.

\subsection*{Strategy}
The construction exploits a basic difference between the Hardy and Bergman shifts: every nonzero invariant subspace of the Hardy shift has a one-dimensional wandering subspace, whereas the Bergman shift has invariant subspaces $\cL$ with $\dim\cL\ominus t\cL=2$.
The restriction of $\Hil$ to a diagonal $\{w=\tau z\}$ is the Bergman space (cf.\ \cite{GSZZ09}). We build $F$ so that on each of a dense set of diagonals, the restrictions of $F$ and $G$ represent the two independent classes of a (rescaled) index-two Bergman subspace. This makes it possible to recover the coefficients $[w^k]p$ of $p$ from $pF+qG$ by bounded linear functionals on $\cM$ (\cref{subsec:recovery}), which forces $d_n(\cM)=2n$. A quantitative version of the same argument shows that these functionals grow too slowly to be compatible with $z\cM+w\cM$ being closed (\cref{subsec:essential}).

\subsection{Bergman invariant subspaces of index two}\label{subsec:bergman}
Let $A^2=A^2(\D)$ be the Bergman space with normalized area measure, in the variable $t$. For $h(t)=\sum_{j\ge0}h_jt^j$,
\[
\|h\|_{A^2}^2=\sum_{j\ge0}\frac{|h_j|^2}{j+1},\qquad\text{so}\qquad \|th\|_{A^2}^2\ge\frac{\|h\|_{A^2}^2}{2},
\]
and multiplication $M_t$ is bounded below. The lattice of $M_t$-invariant subspaces of $A^2$ is very rich \cite{ARS05,ABFP85}; in particular, for every $k\in\N\cup\{\infty\}$ there is a closed $M_t$-invariant subspace $\cL$ with $\dim\cL\ominus t\cL=k$ \cite{ABFP85,Hed93,HRS96}.

Fix such an $\cL$ with $\dim\cL/t\cL=2$. After dividing out the largest power of $t$ common to the elements of $\cL$, evaluation at $0$ is a nonzero functional on $\cL/t\cL$; choosing a basis outside its kernel, we obtain $h_1,h_2\in\cL$ with $h_1(0)=h_2(0)=1$ whose classes form a basis of $\cL/t\cL$.

For $N\ge1$ put $\cL(t^N)=\{h(t^N):h\in\cL\}$ and
\[
\cL_N=\bigoplus_{r=0}^{N-1}t^r\cL(t^N),\qquad \cB_{i,N}=t\cL_N+\C\,h_i(t^N)\quad(i=1,2).
\]
For $0\le r<N$ and $h(t)=\sum_\ell a_\ell t^\ell$,
\begin{equation}\label{eq:rescale}
\frac1N\|h\|_{A^2}^2\le\|t^rh(t^N)\|_{A^2}^2=\sum_{\ell\ge0}\frac{|a_\ell|^2}{N\ell+r+1}\le\|h\|_{A^2}^2 ,
\end{equation}
so each $t^r\cL(t^N)$ is closed; the summands are mutually orthogonal, so $\cL_N$ is closed. Since
\[
t\cL_N=(t\cL)(t^N)\oplus\bigoplus_{r=1}^{N-1}t^r\cL(t^N)\subseteq\cL_N ,
\]
$\cL_N$ is $M_t$-invariant, and $h\mapsto h(t^N)$ induces an isomorphism $\cL/t\cL\to\cL_N/t\cL_N$. Thus $\cL_N/t\cL_N$ is two-dimensional with basis $\{h_i(t^N)+t\cL_N\}_{i=1,2}$. As $M_t$ is bounded below, $t\cL_N$ and hence $\cB_{i,N}$ are closed, and $t\cB_{i,N}\subseteq t\cL_N\subseteq\cB_{i,N}$.
If $b\in\cB_{i,N}$ and $b(0)=1$, writing $b=b_0+\lambda h_i(t^N)$ with $b_0\in t\cL_N$ and evaluating at $0$ gives $\lambda=1$. Hence
\begin{equation}\label{eq:class-fixed}
b\in\cB_{i,N},\ b(0)=1\implies b+t\cL_N=h_i(t^N)+t\cL_N .
\end{equation}

\begin{lemma}\label{lem:projections-to-zero}
The projections $P_{i,N}=P_{\cB_{i,N}^\perp}$ on $A^2$ converge strongly to $0$ as $N\to\infty$.
\end{lemma}

\begin{proof}
For a polynomial $p$ we have $p\,h_i(t^N)\in\cB_{i,N}$, and by \eqref{eq:rescale} (with $r=0$; note $h_i-1$ has no constant term), $\|h_i(t^N)-1\|_{A^2}^2\le\frac2N\|h_i-1\|_{A^2}^2$. Hence
\[
\|P_{i,N}p\|=\dist(p,\cB_{i,N})\le\|p\,(1-h_i(t^N))\|_{A^2}\le\|p\|_\infty\|1-h_i(t^N)\|_{A^2}\to0 .
\]
Polynomials are dense and $\|P_{i,N}\|\le1$, so $P_{i,N}\to0$ strongly.
\end{proof}

\subsection{Diagonal constraints}\label{subsec:constraints}
For $\tau\in\T$ let $\rho_\tau\colon H\to A^2$, $(\rho_\tau u)(t)=u(t,\tau t)$, be restriction to the diagonal $\{w=\tau z\}$. It is a contraction \cite{Rud69}, and its adjoint $J_\tau=\rho_\tau^*$ is given by
\[
J_\tau(t^k)=\frac1{k+1}\sum_{\ell=0}^k z^{k-\ell}(\bar\tau w)^\ell ,
\]
which shows that $J_\tau$ is an isometry. For $\sigma\neq\tau$, the operator $J_\sigma^*J_\tau$ on $A^2$ is diagonal, with eigenvalue $\frac1{k+1}\sum_{\ell=0}^k(\sigma\bar\tau)^\ell\to0$ on $t^k$; hence it is compact, and by \cref{lem:projections-to-zero},
\begin{equation}\label{eq:cross-decay}
\|J_\sigma^*J_\tau P_{i,N}\|\longrightarrow0\qquad(N\to\infty,\ \sigma\neq\tau).
\end{equation}

Let $\Omega=\bigcup_{j\ge1}\{\tau\in\T:\tau^{2^j}=1\}$ be the set of dyadic roots of unity; it is invariant under $\tau\mapsto-\tau$. Enumerate its pairs of opposite points as $\{\tau_m,-\tau_m\}$, $m\ge1$, and put
\[
\sigma_{2m-1}=\tau_m,\qquad\sigma_{2m}=-\tau_m .
\]
Let $\epsilon_j=c\,e^{-j^2}$ for $j\ge0$, where $c>0$ is so small that
\[
s:=\sum_{j\ge0}\epsilon_j^2<1\qquad\text{and}\qquad\frac{s}{1-s}<\varepsilon^2 .
\]
Using \eqref{eq:cross-decay} and $\|P_{i,N}1\|\to0$, choose integers $N_1,N_2,\dots$ recursively so that the subspaces
\[
\cV_0=\C1,\qquad \cV_{2m-1}=J_{\tau_m}\cB_{1,N_m}^\perp,\qquad \cV_{2m}=J_{-\tau_m}\cB_{2,N_m}^\perp
\]
of $H$ satisfy
\begin{equation}\label{eq:almost-orthogonal}
|\ip{v_i}{v_j}|\le\epsilon_i\epsilon_j\|v_i\|\|v_j\|\qquad(v_i\in\cV_i,\ v_j\in\cV_j,\ i\neq j).
\end{equation}
This is possible because, for $u\in A^2$ and $v\in\cB_{i,N}^\perp$, $|\ip{J_\sigma u}{J_\tau v}|\le\|J_\sigma^*J_\tau P_{i,N}\|\,\|u\|\|v\|$, a bound uniform in $u$, which handles both the earlier spaces and the other member of the new pair; and $|\ip{1}{J_\tau v}|=|\ip{1}{v}_{A^2}|\le\|P_{i,N}1\|\,\|v\|$, since $J_\tau^*1=1$.

For finitely many $v_j\in\cV_j$, \eqref{eq:almost-orthogonal} and the Cauchy--Schwarz inequality give
\[
2\sum_{j<k}\epsilon_j\epsilon_k\|v_j\|\|v_k\|\le\Bigl(\sum_j\epsilon_j\|v_j\|\Bigr)^2\le s\sum_j\|v_j\|^2,
\]
hence
\begin{equation}\label{eq:riesz}
(1-s)\sum_{j\ge0}\|v_j\|^2\le\Bigl\|\sum_{j\ge0}v_j\Bigr\|^2\le(1+s)\sum_{j\ge0}\|v_j\|^2 .
\end{equation}
Let $\cV$ be the closed linear span of $\bigcup_{k\ge1}\cV_k$. By \eqref{eq:riesz}, every element of $\cV$ has the form $\sum_{k\ge1}v_k$ with $v_k\in\cV_k$ and $\sum_k\|v_k\|^2<\infty$, and, taking $v_0=1$, $\dist(1,\cV)^2\ge1-s$. Define
\[
F_0=P_{\cV^\perp}1,\qquad a=F_0(0,0)=\ip{F_0}{1}=\|F_0\|^2,\qquad F=F_0/a,\qquad G(z,w)=F(z,-w).
\]
Then $F(0,0)=1$, $a=\dist(1,\cV)^2\ge1-s$, and since $F-1\perp1$,
\[
\|F-1\|^2=\|F\|^2-1=a^{-1}-1\le\frac{s}{1-s}<\varepsilon^2 .
\]

\begin{lemma}\label{lem:diagonal-classes}
For every $m\ge1$,
\[
\rho_{\tau_m}F\in\cB_{1,N_m},\qquad\rho_{\tau_m}G=\rho_{-\tau_m}F\in\cB_{2,N_m}.
\]
Consequently, for each slope $\xi\in\{\tau_m,-\tau_m\}$, the classes of $\rho_\xi F$ and $\rho_\xi G$ form a basis of $\cL_{N_m}/t\cL_{N_m}$.
\end{lemma}

\begin{proof}
If $g\in\cB_{1,N_m}^\perp$, then $J_{\tau_m}g\in\cV_{2m-1}\subseteq\cV$, so $\ip{\rho_{\tau_m}F}{g}=\ip{F}{J_{\tau_m}g}=0$. Hence $\rho_{\tau_m}F\in\cB_{1,N_m}$; similarly $\rho_{-\tau_m}F\in\cB_{2,N_m}$, and $\rho_{\tau_m}G=\rho_{-\tau_m}F$, $\rho_{-\tau_m}G=\rho_{\tau_m}F$. All these restrictions take the value $1$ at $0$, so the last assertion follows from \eqref{eq:class-fixed}.
\end{proof}

\subsection{Recovery of coefficients and the dimensions \texorpdfstring{$d_n(\cM)$}{dn(M)}}\label{subsec:recovery}
Fix a slope $\xi\in\Omega$, say $\xi\in\{\tau_m,-\tau_m\}$, and put $N=N_m$, $f=\rho_\xi F$, $g=\rho_\xi G$. By \cref{lem:diagonal-classes}, for every $n\ge1$ the classes of $t^kf,\ t^kg$ $(0\le k<n)$ form a basis of the finite-dimensional space $\cL_N/t^n\cL_N$ (note that $t^n\cL_N$ is closed).

Let $y=pF+qG$ with $p,q\in\C[z,w]$, and write $p(t,\xi t)=\sum_i\alpha_it^i$, $q(t,\xi t)=\sum_i\beta_it^i$. Then $\rho_\xi y=p(t,\xi t)f+q(t,\xi t)g\in\cL_N$ and
\[
\rho_\xi y+t^n\cL_N=\sum_{i=0}^{n-1}\bigl(\alpha_it^if+\beta_it^ig\bigr)+t^n\cL_N .
\]
Since the coordinate functionals on $\cL_N/t^n\cL_N$ are bounded and $\rho_\xi$ is a contraction, there are constants $C_{i,\xi}$, independent of $y$, with
\begin{equation}\label{eq:coeff-bound}
\max\{|\alpha_i|,|\beta_i|\}\le C_{i,\xi}\|\rho_\xi y\|\le C_{i,\xi}\|y\|\qquad(i\ge0).
\end{equation}
Let \([z^iw^k]p\) be the coefficient of \(z^i w^k\) in $p$. When $i = 0$, we write \([z^iw^k]p\) by \([w^k]p\).
Now $[t^k]\,p(t,\xi t)=\sum_{\ell=0}^k\xi^\ell[z^{k-\ell}w^\ell]p$, which is equal to $\alpha_k$ above. Choose $j$ with $2^j>k$. If $0\le\ell<k<2^j$, then $\sum_{\xi^{2^j}=1}\xi^{\ell-k}=0$, so averaging over the $2^j$-th roots of unity (all of which lie in $\Omega$) gives
\[
[w^k]p=\frac1{2^j}\sum_{\xi^{2^j}=1}\xi^{-k}\,[t^k]\,p(t,\xi t),
\qquad\text{hence}\qquad
\bigl|[w^k]p\bigr|\le\frac1{2^j}\sum_{\xi^{2^j}=1}C_{k,\xi}\,\|pF+qG\| .
\]
The same holds for $q$. Therefore the linear functionals
\[
\Lambda_{F,k}(pF+qG)=[w^k]p,\qquad \Lambda_{G,k}(pF+qG)=[w^k]q
\]
are well defined and bounded on the dense subspace $\{pF+qG:p,q\in\C[z,w]\}$ of $\cM$, and extend to bounded linear functionals on $\cM$.

\begin{proof}[Proof of \cref{thm:example}\textup{(i)}]
Recall that $d_n(\cM)\le2n$. For polynomials $p,q$ and $0\le k<n$, $\Lambda_{F,k}(z(pF+qG))=[w^k](zp)=0$ and $\Lambda_{F,k}(w^n(pF+qG))=[w^k](w^np)=0$; by continuity $\Lambda_{F,k}$ vanishes on $\overline{z\cM+w^n\cM}$, and similarly for $\Lambda_{G,k}$. Since, for $0\le k,l<n$,
\[
\Lambda_{F,k}(w^lF)=\Lambda_{G,k}(w^lG)=\delta_{kl},\qquad \Lambda_{F,k}(w^lG)=\Lambda_{G,k}(w^lF)=0,
\]
the $2n$ vectors $w^lF,\ w^lG$ $(0\le l<n)$ are linearly independent modulo $\overline{z\cM+w^n\cM}$. Hence $d_n(\cM)=2n$.
\end{proof}

\subsection{The sum \texorpdfstring{$z\cM+w\cM$}{zM+wM} is not closed}\label{subsec:essential}
Write $\lambda_k=\Lambda_{F,k}$. Then $\lambda_k$ vanishes on $z\cM$, and $\lambda_k(pF+qG)=[w^k]\,p(0,w)$ for polynomials $p,q$. Approximating bounded multipliers by their dilates and these by polynomials, we get
\begin{equation}\label{eq:lambda-bounded}
\lambda_k(rF+sG)=[w^k]\,r(0,w)\qquad(r,s\in H^\infty(\D^2)).
\end{equation}
Moreover $\lambda_k(w(pF+qG))=[w^k](wp)=[w^{k-1}]p$, so by continuity
\begin{equation}\label{eq:lambda-shift}
\lambda_k(wv)=\lambda_{k-1}(v)\qquad(v\in\cM,\ k\ge1).
\end{equation}

\begin{lemma}\label{lem:closed-growth}
If $z\cM+w\cM$ is closed, then there is $C>0$ with $\|\lambda_k\|\le C^k\|\lambda_0\|$ for all $k\ge0$.
\end{lemma}

\begin{proof}
If $z\cM+w\cM$ is closed, then it has finite codimension in $\cM$ (by (i) with $n=1$) and $\cM=\C F+\C G+z\cM+w\cM$. The bounded surjection $\C^2\oplus\cM\oplus\cM\to\cM$, $(\alpha,\beta,u,v)\mapsto\alpha F+\beta G+zu+wv$, is open, so there is $C>0$ such that every $y\in\cM$ can be written $y=\alpha F+\beta G+zu+wv$ with $\|v\|\le C\|y\|$. By \eqref{eq:lambda-shift} and since $\lambda_k$ vanishes on $F$, $G$ (for $k\ge1$) and on $z\cM$,
\[
|\lambda_k(y)|=|\lambda_{k-1}(v)|\le\|\lambda_{k-1}\|\,C\|y\|\qquad(k\ge1).
\]
Thus $\|\lambda_k\|\le C\|\lambda_{k-1}\|$, and the claim follows by induction.
\end{proof}

We now construct elements $y_m\in\cM$ that violate this bound.

\emph{Step 1: decay of the components of $F$.}
Since $1-F_0\in\cV$, there are $v_j\in\cV_j$ $(j\ge1)$ with $1-F_0=\sum_{j\ge1}v_j$ and $\sum_j\|v_j\|^2<\infty$. As $F_0\perp\cV_j$, we have $P_{\cV_j}1=v_j+\sum_{i\ge1,\,i\neq j}P_{\cV_j}v_i$, and by \eqref{eq:almost-orthogonal}, $\|P_{\cV_j}v_i\|\le\epsilon_i\epsilon_j\|v_i\|$ for $i\neq j$, and $\|P_{\cV_j}1\|\le\epsilon_0\epsilon_j$. Hence, by Cauchy--Schwarz,
\[
\|v_j\|\le\epsilon_0\epsilon_j+\epsilon_j\Bigl(\sum_{i\ge1}\epsilon_i^2\Bigr)^{1/2}\Bigl(\sum_{i\ge1}\|v_i\|^2\Bigr)^{1/2}=:C_1\epsilon_j .
\]
Write $v_j=J_{\sigma_j}b_j$ with $b_j\in A^2$; then $\|b_j\|_{A^2}=\|v_j\|\le C_1\epsilon_j$, and $F=a^{-1}(1-\sum_{j\ge1}v_j)$.

\emph{Step 2: truncations.} Put
\[
F_m=a^{-1}\Bigl(1-\sum_{j=1}^{2m}v_j\Bigr),\qquad G_m(z,w)=F_m(z,-w),
\]
\[
Q_m(z,w)=\prod_{j=1}^m(w^2-\tau_j^2z^2)=\prod_{l=1}^{2m}(w-\sigma_lz).
\]
Then
\begin{equation}\label{eq:truncation-error}
\|G-G_m\|=\|F-F_m\|\le a^{-1}\sum_{j>2m}\|v_j\|\le a^{-1}C_1\sum_{j>2m}\epsilon_j .
\end{equation}

\emph{Step 3: a bounded multiplier.}
Let $A_j(t)=\int_0^tb_j(\varsigma)\,d\varsigma$. If $b_j(t)=\sum_kb_{j,k}t^k$, then $A_j(t)=\sum_k\frac{b_{j,k}}{k+1}t^{k+1}$, so $\|A_j\|_{H^2(\D)}\le\|b_j\|_{A^2}\le C_1\epsilon_j$. Since $(\bar\sigma w-z)\sum_{\ell=0}^kz^{k-\ell}(\bar\sigma w)^\ell=(\bar\sigma w)^{k+1}-z^{k+1}$, the formula for $J_\sigma$ gives
\begin{align*}
v_j(z,w) = J_{\sigma_j}b_j (z,w) = \sum_{k \ge 0} \frac{b_{j,k}}{k+1} \sum_{l=0}^k z^{k-l} (\bar{\sigma}_j w)^l,
\end{align*}
and
\begin{equation}\label{eq:telescoping}
(w-\sigma_jz)\,v_j(z,w)=\sigma_j\bigl(A_j(\bar\sigma_jw)-A_j(z)\bigr).
\end{equation}
The function $\Phi(\zeta)=\sum_{j\ge1}2^j\bigl(|A_j^*(\zeta)|+|A_j^*(\bar\sigma_j\zeta)|\bigr)$ satisfies $\|\Phi\|_{L^2(\T)}\le2C_1\sum_j2^j\epsilon_j<\infty$, so $\log(1+\Phi)$ is integrable. Let $d$ be the outer function with $|d^*|=(1+\Phi)^{-1}$. Then $\|d\|_\infty\le1$, and since $dA_j\in H^2$ has boundary values bounded by $2^{-j}$,
\[
\|d(z)A_j(z)\|_\infty\le2^{-j},\qquad\|d(w)A_j(\bar\sigma_jw)\|_\infty\le2^{-j}.
\]
Put $b(z,w)=d(z)d(w)d(-w)$, so that $b(z,-w)=b(z,w)$ and $b(0,0)=d(0)^3\neq0$. By \eqref{eq:telescoping}, $\|(w-\sigma_jz)\,b\,v_j\|_\infty\le2^{1-j}$. Each factor $w-\sigma_lz$ has sup norm $2$, so for $1\le j\le2m$,
\[
\|bQ_mv_j\|_\infty\le2^{2m-1}\|(w-\sigma_jz)\,b\,v_j\|_\infty\le4^m2^{-j},
\]
and therefore
\[
\|bQ_mF_m\|_\infty\le a^{-1}\Bigl(4^m+\sum_{j=1}^{2m}4^m2^{-j}\Bigr)\le2a^{-1}4^m .
\]
Since $b$ and $Q_m$ are even in $w$, $bQ_mG_m(z,w)=(bQ_mF_m)(z,-w)$, and the same bound holds for $bQ_mG_m$.

\emph{Step 4: the elements $y_m$.} Put
\[
y_m=(bQ_mG_m)\,F-(bQ_mF_m)\,G\in\cM,
\]
which lies in $\cM$ by \cref{lem:multiplier}. Since $Q_m(0,w)=w^{2m}$, \eqref{eq:lambda-bounded} gives
\[
\lambda_{2m}(y_m)=[w^{2m}]\bigl(b(0,w)\,w^{2m}G_m(0,w)\bigr)=b(0,0)\,G_m(0,0)\longrightarrow b(0,0)\neq0,
\]
because $G_m(0,0)=F_m(0,0)\to F(0,0)=1$ by \eqref{eq:truncation-error}. On the other hand,
$y_m=(bQ_mG_m)(F-F_m)-(bQ_mF_m)(G-G_m)$, so by Step 3 and \eqref{eq:truncation-error},
\[
\|y_m\|\le2\cdot2a^{-1}4^m\cdot a^{-1}C_1\sum_{j>2m}c\,e^{-j^2}\le C_2\,4^me^{-4m^2}
\]
for a constant $C_2$.

\begin{proof}[Proof of \cref{thm:example}\textup{(iii)}]
If $z\cM+w\cM$ were closed, \cref{lem:closed-growth} would give
\[
|\lambda_{2m}(y_m)|\le\|\lambda_{2m}\|\,\|y_m\|\le C^{2m}\|\lambda_0\|\,C_2\,4^me^{-4m^2}\longrightarrow0,
\]
contradicting $\lambda_{2m}(y_m)\to b(0,0)\neq0$. Hence $z\cM+w\cM$ is not closed.

Since $z\cM+w\cM=z\cM\oplus TW$ (\cref{sec:dimensions}), the range of $T$ is not closed. Hence there are unit vectors $u_n\in(\ker T)^\perp$ with $Tu_n\to0$. They converge weakly to $0$: for $v\in W$, $\ip{u_n}{T^*v}=\ip{Tu_n}{v}\to0$, and $\ran T^*$ is dense in $(\ker T)^\perp$. By \eqref{eq:XstarX}, $\|X_\cM u_n\|^2=1-\|Tu_n\|^2\to1$, whereas every compact operator maps $(u_n)$ to a norm-null sequence. Therefore $\|X_\cM\|_e\ge1$, while $\|X_\cM\|\le1$ by \eqref{eq:XstarX}. This proves $\|X_\cM\|_e=\|X_\cM\|=1$.

Finally, with the notation of Lemma~\ref{lem:core-fringe},
we have
\[
    X_\cM=-R_z^*C_\cM VP.
\]
Since $C_\cM= P-Q = P_W - P_{wW}$, it follows that
\[
    1=\|X_\cM\|_{\mathrm e}
    \leq\|C_\cM\|_{\mathrm e}
    \leq\|C_\cM\|\leq1.
\]
Hence $\|C_\cM\|_{\mathrm e}=\|C_\cM\|=1$, and $C_\cM$ is not compact.
\end{proof}

\begin{remark}
The counterexample also admits a direct algebraic interpretation in terms of the characterization in \cref{prop:rank}.
Let $\mathcal R=H^\infty(\D)$ and
\[
    \mathcal G=\mathcal R\cdot PF+\mathcal R \cdot PG.
\]
Suppose that
\[
    b_1(T)PF+b_2(T)PG=0
\]
for some $b_1,b_2\in\mathcal R$.
By \eqref{eq:functional-calculus},
\[
    b_1(w)F+b_2(w)G\in zM.
\]
Applying the coefficient functionals $\Lambda_{F,k}$ and $\Lambda_{G,k}$ gives
\[
    [w^k]b_1=[w^k]b_2=0,\qquad k\geq0.
\]
Thus $b_1=b_2=0$, and consequently
\[
    \mathcal G\cong\mathcal R^2.
\]
In particular, the failure of the Hilbert--Schmidt property in this example reflects the presence of two algebraically independent directions in the wandering subspace.
\end{remark}

\begin{remark}
By using the same argument as in the proof of Theorem \ref{thm:example},
for every integer $r \geq 2$, there exist $F_1, \ldots, F_r$ such that $M = [F_1, \ldots, F_r]$ with $\dim M/ \overline{zM + w^n M} = rn, n \geq 1$.
\end{remark}

\bigskip
\subsection*{Disclosure of AI Assistance}
Generative artificial intelligence, specifically ChatGPT (OpenAI, Astra 6.2), was used as a research aid throughout the development of this work.

The results on principal submodules build upon C. Zu's previous work and ideas on homogeneous principal submodules and were developed further with AI assistance. The idea of characterizing Hilbert–Schmidt submodules through the model theory of contractions originated with S. Luo, who also proposed investigating finitely generated submodules containing nonzero bounded analytic functions, sums of Hilbert–Schmidt submodules, and zero-based submodules. The idea of investigating the minimal function and the structure of the Jordan model through quotient space dimensions originated with R. Yang. The corresponding results were developed through mathematical discussions among all the authors, with the assistance of ChatGPT.

The original construction of the two-generated counterexample was provided by ChatGPT. The authors subsequently developed a thorough understanding of the construction, simplified its proof, and refined it into the form presented in this paper. The algebraic rank-one characterization arose from a connection suggested by ChatGPT during mathematical discussions with the authors.

Throughout the development of this work, all the authors actively participated in the mathematical discussions, critically examined the AI-assisted results and their proofs, developed a deeper understanding of their underlying mathematical ideas and interconnections, refined the arguments, and organized them into the coherent theoretical framework presented in this paper. The authors take full responsibility for the mathematical correctness and scholarly integrity of the final manuscript.

\medskip

\subsection*{Author contributions}
Shuaibing Luo, Rongwei Yang, and Chao Zu contributed equally to the conception, development, and writing of this manuscript.

\subsection*{Conflict of interest}
The authors declare no conflicts of interest.

\subsection*{Data availability statement}
This article is theoretical and has no associated research datasets.

\subsection*{Funding}
S. Luo was supported by the National Natural Science Foundation of China (12271149), Natural Science Foundation of Hunan Province (2024JJ2008). 
C. Zu was supported by the National Natural Science Foundation of China (Grant No. 12401151).


\end{document}